\documentclass[11pt,letterpaper]{amsart}

\usepackage{amsfonts}
\usepackage{amssymb}
\usepackage{amsmath}
\usepackage{amsthm}
\usepackage{enumerate}
\usepackage[all]{xy}
\usepackage{graphicx}
\usepackage{appendix}
\usepackage{hyperref}
\usepackage{float}

\newtheorem{theorem}{Theorem}
\newtheorem{corollary}{Corollary}
\newtheorem{lemma}{Lemma}
\newtheorem{remark}{Remark}

\newtheorem{example}{Example}
\newtheorem{proposition}{Proposition}

\newtheorem*{starthma}{Theorem A}
\newtheorem*{startcoa}{Corollary A}

\theoremstyle{definition}
\newtheorem{definition}{Definition}

\def\C{\mathbb C}

\def\T{\mathbb T}
\def\N{\mathbb N}
\def\ba{\mathbf a}

\def\Z{\mathbb Z}

\def\B{\mathcal{B}}
\def\m{\mu}
\def\one{{\bf 1}}

\makeatletter
\@namedef{subjclassname@2020}{%
  \textup{2020} Mathematics Subject Classification}
\makeatother

\begin{document}

\title[Uniformly Behaved Sequences]
{Uniformly Behaved Sequences and Ergodicity}

\author{Yunping Jiang}
\address[]{Department of Mathematics\\
 Queens College of the City University of New York\\
 Flushing, NY 11367-1597\\
 and\\
 The Ph.D. Program in Mathematics\\
 Graduate Center of the City University of New York;
 New York, NY 10016}
 \email[Jiang]{yunping.jiang@qc.cuny.edu}

\author{Jessica Liu}
\address[]{Department of Mathematics\\
Graduate Center of the City University of New York;
 New York, NY 10016}
 \email[Liu]{yliu11@gradcenter.cuny.edu}

\author{Hao Xing}
\address[]{
 Department of Mathematics\\
Graduate Center of the City University of New York;
 New York, NY 10016}
 \email[Xing]{hao.xing43@gc.cuny.edu}

 



\begin{abstract}
We study the convergence of averages along uniformly behaved sequences in $\mathbb N$ and discuss generalizations of classical ergodic theorems. In particular, we generalize the uniform ergodic theorem to uniformly behaved sequences in $\mathbb N$ and ${\bf a}$-mean Lyapunov stable dynamical systems. 
Furthermore, we construct uniformly behaved subsequences of $\mathbb N$ with arbitrary density and uniformly behaved sequences in $\mathbb N$ that are not subsequences of $\mathbb N$. 
Finally, we prove that all Denjoy counterexamples of circle homeomorphisms and all interval maps with zero topological entropy are ${\bf a}$-MLS for 
every uniformly behaved sequence ${\bf a}$.  
\end{abstract}

\maketitle

\section{\bf Introduction}\label{sec:1}

We use $\N$ to denote the set of natural numbers. One of the important properties of natural numbers is the uniform distribution property; that is, for any irrational number $0<\theta<1$, the sequence 
$$
\{ n\theta \;|\; n\in \N\}
$$
is uniformly distributed in the unit interval $[0,1]$:
for any $0 \leq s < t \leq 1$,
$$
\lim_{N \to \infty} \frac{\#\{1 \leq n \leq N \mid s \leq n\theta \bmod 1 \leq t\}}{N} = t - s.
$$
It is usually called that the sequence ${\bf n} =(n\theta)_{n\in \N}$ is uniformly distributed modulo $1$. Another number-theoretic property of $\N$ is that it contains an arithmetic progression with any common difference. 

We consider an arbitrary sequence $\ba=(a_{n})_{n\in \N}$ taking values in $\N$ that preserves both properties asymptotically in~\cite{JL}, and call such a sequence uniformly behaved in $\N$.    
 
 \medskip
 \begin{definition}~\label{defubs}
 We say $\ba$ is uniformly behaved in $\N$ if for any $0<\theta <1$,
\begin{equation}~\label{ubse}
 \lim_{N\to \infty} \frac{1}{N} \sum_{n=1}^{N} e^{2\pi i a_{n} \theta} =0.
\end{equation}
\end{definition}

The Weyl criterion (refer to~\cite[Chapter 1, Theorem 2.2]{KN} says that for any irrational number $0<\theta <1$, Equation (\ref{ubse}) is equivalent to that the sequence $\{ a_{n}\theta\;|\; n\in \N\}$ is uniformly distributed modulo $1$: 
$$
\lim_{N \to \infty} \frac{\#\{1 \leq n \leq N \mid s \leq a_{n}\theta \bmod 1 \leq t\}}{N} = t - s.
$$
For all rational numbers $\theta\not=0$, Equation (\ref{ubse}) is equivalent to the fact that it contains an arithmetic progression of any common difference asymptotically: for every $m \in \mathbb{N}$ and $0 \leq r < m$,
$$
\lim_{N \to \infty} \frac{\#\{1 \leq n \leq N \mid a_n \theta \equiv r \pmod{m}\}}{N} = \frac{1}{m}.
$$
(Refer to \cite[Chapter 5, Corollary 1.1]{KN}, where it is called uniformly distributed in $\mathbb{Z}$.) 

\begin{remark}
Definition~\ref{defubs} closely relates to the Hartman uniform distribution on a locally compact abelian group $G$ (see~\cite[Chapter 4, Definition 5.6]{KN}). Applying this abstract definition to the additive integer group $\Z$ (see~\cite[Chapter 4, Example 5.11]{KN}), the Hartman uniform distribution on $\Z$ is equivalent to being uniformly behaved on $\N$. Other definitions on sequences of real numbers (see~\cite{BKQW}, where they call them ergodic) and on the Bohr group (see~\cite{BE}) also relate to the Hartman uniform distribution and to our definition of uniformly behaved. Since we are only interested in the similarity between $\N$ and $\ba$, we keep using the term ``a uniformly behaved sequence in $\N$'' in this paper.
\end{remark}

A basic example of a uniformly behaved sequence in $\N$ is the sequence ${\bf n}=(n)_{n\in \N}$ of all natural numbers. 
A classic but non-trivial example ${\bf \Omega}=(\Omega(n))_{n\in \N}$ of a uniformly behaved sequence in $\N$ is given by the prime Omega function $\Omega (n)$ defined as 
$$
\Omega (n) =k_{1} +\cdots +k_{r}
$$
where $n=p_{1}^{k_{1}}\cdots p_{r}^{k_{r}}$ is the prime factor decomposition of $n$ 
(see~\cite{P,S,D} and also refer to~\cite{BR,Ri} and to~\cite{JL}). Note that ${\bf \Omega}$ is not a subsequence in $\N$. 

In~\cite{JL}, using the oscillating sequences defined in~\cite{FJ}, we found many other uniformly behaved subsequences, including the Liouville function, the index sequence for $1$ in the Thue-Morse sequence, and the index sequence for $1$ in the Rudin-Shapiro sequence. These sequences share the property that their density in $\N$ is $1/2$. We would like to have examples of uniformly behaved sequences whose densities in $\N$ are not $1/2$, in particular, whose densities are $0$. We would also like to have examples of uniformly behaved sequences other than ${\bf \Omega}$ which are not subsequences of $\N$. 

{\em The first main purpose of this paper is to construct examples of uniformly behaved subsequences in $\N$ with arbitrary density in $[0, 1]$ and examples of uniformly behaved sequences, which are not subsequences of $\N$, other than ${\bf \Omega}$.}

The von Neumann $L^{2}$-mean ergodic theorem, the Birkhoff pointwise ergodic theorem, and 
the uniform ergodic theorem (also called the Oxtoby theorem or the uniform ergodic theorem of Gottschalk–Hedlund) are three foundational results of ergodic theory. They address the same fundamental phenomenon for long-term time averages but in different senses. Together, they bridge functional analysis, probability, dynamical systems, and statistical mechanics. 

Suppose $(X, \B, \m)$ is a probability space and $f:X\to X$ is a measure-preserving map. For any function $\phi$ on $X$, consider Cesaro means,
$$
S_{N}\phi (x) =\frac{1}{N} \sum_{n=1}^{N} \phi (f^{n}x), \quad N\geq 1.
$$
The von Neumann $L^{2}$-mean ergodic theorem guarantees that for any $\phi \in L^{2} (\m)$, 
$$
\lim_{N\to \infty} \big\| S_{N}\phi-\overline{\phi}\big\|_{L^{2}(\m)}=0,
$$
where $\overline{\phi}$ is an $f$-invariant function in $L^{2} (\m)$. 
The Birkhoff pointwise ergodic theorem gives us the convergence for almost all points in $X$ when $\phi \in L^{1} (\m)$, 
$$
\lim_{N\to \infty} S_{N}\phi (x) =\overline{\phi}(x), \quad  \hbox{for $\mu$-a.e. $x\in X$}.
$$
In particular, if $\m$ is ergodic, then $\overline{\phi} =\int_{X}\phi \;d\m$ is a constant function. Furthermore, when $X$ is a compact metric space and $f$ is uniquely ergodic, the uniform ergodic theorem says that for any continuous function $\phi$ on $X$, 
$$
\lim_{N\to \infty} S_{N}\phi (x) =\int_{X} \phi \;d\m \quad  \hbox{for every $x\in X$ uniformly}.
$$
 
{\em The second main purpose of this paper is to examine whether we have the uniform ergodic theorem along a uniformly behaved sequence.}

Suppose $\ba=(a_{n})_{n\in \N}$ is a sequence taking values in $\N$. For any function $\phi$ on $X$, consider the $\ba$-means,
\begin{equation}~\label{amean}
S_{N}^{\ba}\phi (x) =\frac{1}{N} \sum_{n=1}^{N} \phi (f^{a_{n}}x), \quad N\geq 1.
\end{equation}
When $a_{n}=n$, the $\ba$-means are the Cesaro means. 
When $\ba$ is uniformly behaved in $\N$, we have a generalized von Neumann $L^{2}$-mean ergodic theorem for  
$S_{N}^{\ba}\phi$ but the Birkhoff pointwise ergodic theorem 
fails for $S_{N}^{\ba}\phi$ in general. However, we proved the uniform ergodicity theorem for $S_{N}^{\ba}\phi$:

\medskip
\begin{starthma}~\label{thma}
Suppose $X$ is a compact metric space and $f: X\to X$ is a continuous map. Suppose $\m$ is an $f$-invariant probability measure on $X$ and $Y=\hbox{supp} (\m)$ is the support of $\m$. Suppose $\ba$ is a uniformly behaved sequence in $\N$ and $f: Y\to Y$ is an invertible $\ba$-MLS dynamical system. Then, for any continuous function $\phi$ on $Y$, 
$$
\lim_{N\to \infty} S_{N}^{\ba}\phi (x) = \overline{\phi} (x), \quad \hbox{for every $x\in Y$ uniformly,}
$$  
where $\overline{\phi}$ is an $f$-invariant continuous function 
\end{starthma}

When $\m$ is ergodic, then $\overline{\phi}=\int_{X}\phi \;d\m$ in Theorems A is a constant function. We also defined the basin $\hbox{Basin}_{\ba} (Y)$ of $\ba$-mean attraction of $Y$. 

\medskip
\begin{startcoa}~\label{cora}
Suppose $X$ is a compact metric space and $f: X\to X$ is a continuous map. Suppose $\m$ is an $f$-invariant ergodic probability measure on $X$ and $Y=\hbox{supp} (\m)$ is the support of $\m$. Suppose $\ba$ is a uniformly behaved sequence in $\N$ and $f: Y\to Y$ is an invertible $\ba$-MLS dynamical system. Then for any continuous function $\phi$ on $X$,
$$
\lim_{N\to \infty} S_{N}^{\ba}\phi (x) = \int_{X}\phi\;d\m \quad \hbox{for every point $x\in {\rm Basin}_{\ba}(Y)$}. 
$$ 
The convergence is uniform on $Y$. 
\end{startcoa}

The result~\cite[Theorem 1]{JL} now follows from Corollary A. Unlike in~\cite{JL}, where we assume unique ergodicity and minimality, Corollary A treats them as consequences (see Corollary~\ref{cor:2}).  

In Theorem A and Corollary A, we use the concept of $\ba$-MLS. {\em The third main purpose of this paper is to show examples of $\ba$-MLS dynamical systems for uniformly behaved sequences $\ba$.} These examples include 
Denjoy counterexamples of circle homeomorphisms, Sturmian dynamical systems, and interval maps with zero topological entropy.

\medskip
The paper is organized as follows. We review, prove, and disprove $L^{2}$ and $L^{1}$ ergodicity as Theorems~\ref{thm:l2},~\ref{thm:loyd},~\ref{thm:sdcor}, and~\ref{thm:ince} in Section~\ref{sec:2} . We prove Theorem A as Theorem~\ref{thm:uet1} and Corollary A as Corollary~\ref{cor:uet2} in Section~\ref{sec:3}. We study Denjoy counterexamples and Sturmian dynamical systems in Theorems~\ref{dce} and~\ref{sds} in Section~\ref{sec:8}, and interval maps with zero topological entropy in Theorem~\ref{zte} in Section~\ref{sec:9}. We give the Bernoulli construction in Theorem~\ref{thm:iid} in Section~\ref{sec:5}, and the digital constructions in Theorem~\ref{thm:sdub}, Theorem~\ref{thm:sd}, and Corollary~\ref{cor:sd} in Sections~\ref{sec:6} and ~\ref{sec:7}.

\medskip
\medskip

\noindent {\bf AI Practice and Acknowledgment:}
We used AI (chatgpt) to check the correctness of several lemmas, propositions, examples, and theorems in the paper and found several related references which we cited in the paper. However, the authors carefully checked all AI-suggested proofs. The authors developed Sections~\ref{sec:8} and~\ref{sec:9} entirely without AI involvement. The possibility explored in Section~\ref{sec:5} was initially suggested by Morgan O'Brien when the first author gave a talk at an AMS meeting in April, 2026. The authors thank him for this valuable suggestion.
This research was partially supported by the Simons Foundation through awards \#523341 and \#942077 and by PSC-CUNY awards.



\medskip
\medskip

\section{\bf \texorpdfstring{$L^{2}$-Mean and $L^{1}$-Mean Ergodicity for $\ba$-Means}{L2-Mean and L1-Mean Ergodicity for ba-Means}}~\label{sec:2}

Suppose $(X,{\mathcal B},\m)$ is a probability space. Suppose $L^{2}(\m)$ is the complex Hilbert space of $L^{2}$-integrable complex functions on $X$ with the inner product
$$
\langle \phi, \psi\rangle_{L^{2}(\m)} =\int_{X} \phi (x) \overline{\psi (x)} \; d\m, \quad \phi, \psi \in L^{2}(\m)
$$
and the norm $\|\phi\|_{L^{2}(\m)}=\sqrt{<\phi, \phi>_{L^{2}(\m)}}$.

Suppose $f:X\to X$ is an invertible measure-preserving map, that is, 
$$
f_{*}\nu (A): =\nu(f^{-1}(A)) =\nu (A), \quad \forall\; A\in {\mathcal B}.
$$ 
Consider the Koopman operator 
$$
U\phi =\phi\circ f: L^{2}(\nu)\to L^{2}(\nu).
$$  
It is a unitary operator; that is, $U^{*}=U^{-1}$. Define the closed subspace 
$$
H_{0}=\{ \phi \in L^{2}(\nu)\;|\; U\phi =\phi\}=ker(I-U).
$$
Every function in $H_{0}$ is $f$-invariant. Let $P: H\to H_{0}$ be the orthogonal projection. We show a generalized version of the von Neumann $L^{2}$-mean ergodic theorem.

\medskip
\begin{theorem}~\label{thm:l2}
Suppose $\ba=(a_n)_{n=1}^{\infty}$ is a uniformly behaved sequence in $\N$. 
Then, for any $\phi \in L^{2}(\m)$, 
$$
\lim_{N\to \infty} \|S_{N}^{\ba} \phi -P\phi\|_{L^{2}(\m)}=0. 
$$
\end{theorem}

\begin{proof}
Let $H=L^{2}(\m)$. 
We simply use $\langle\cdot, \cdot\rangle$ to denote $\langle\cdot, \cdot\rangle_{L^{2}(\m)}$ and $\|\cdot\|_{2}$ to denote $\|\cdot\|_{L^{2}(\m)}$.

Since the Koopman operator $U$ is unitary, 
$$
ker(I-U)=ker(I-U^{*}).
$$
Since the closure of the range 
$$
\overline{R(I-U)}= \big( ker(I-U^{*})\big)^{\perp}=\big(\ker(I-U)\big)^{\perp},
$$
we have that 
$$
H=ker(I-U) \oplus \big(\ker(I-U)\big)^{\perp}= \ker(I-U) \oplus \overline{R(I-U)}.  
$$
Thus,
$$
\phi =P\phi +(I-P)\phi =\phi_{0}+\phi_{1}, \quad \phi_{0}\in ker (I-U), \;\; \phi_{1}\in \overline{R(I-U)}.
$$
This implies that
$$
S_{N}^{\ba} \phi =S_{N}^{\ba} \phi_{0} +S_{N}^{\ba} \phi_{1}=\phi_{0} +S_{N}^{\ba} \phi_{1}.
$$
Since $U\phi_{0} =\phi_{0}=P\phi$, 
$$
\|S_{N}^{\ba} \phi -P\phi\|_{2} = \|S_{N}^{\ba}\phi_{1}\|_{2}.
$$
To prove the theorem, we need to prove the claim:
$$
\lim_{N\to \infty} \|S_{N}^{\ba}\phi_{1}\|_{2}=0.
$$
We prove this claim.

\begin{proof}[Proof of the Claim] 
First, suppose $\phi_{1}$ is in $R(I-U)$, then we have a function $\psi\in H$ such that 
$$
\phi_{1} =(I-U) \psi.
$$
Then 
$$
\| S_{N}^{\ba} \phi_{1}\|^{2}_{2}= \| S_{N}^{\ba} (I-U)\psi\|^{2}_{2} =\|\frac{1}{N}\sum_{n=1}^{N}U^{a_n}\psi - \frac{1}{N}\sum_{n=1}^{N}U^{a_n+1}\psi \|^2_{2}
$$

Let
$$
\T=\{ z\in \C\;|\; |z|=1\}
$$
be the unit circle in the complex plane $\C$. 
The spectral lemma (see~\cite[pp. 94-95]{K}) says that we have a unique finite Borel measure $\sigma =\sigma_{\psi}$ on $\T$ such that 
$$
\langle U^{n}\psi, \psi\rangle = \int_{\T} e^{2\pi i n \theta}\; d\sigma, \quad\forall\;n\in \Z. 
$$
Since $f$ is measure-preserving, a similar calculation as that in the proof of~\cite[Theorem 1]{JL} (which is not difficult to verify) implies that  
\begin{align*}
\|\frac{1}{N}\sum_{n=1}^{N}U^{a_n}\psi - \frac{1}{N}\sum_{n=1}^{N}U^{a_n+1}\psi \|^2_{2} &=
\int_{\T}\left| \frac{1}{N}\sum_{n=1}^{N} e^{2\pi i a_n\theta} - \frac{1}{N}\sum_{n=1}^{N} e^{2\pi i(a_n+1)\theta}\right|^2 \;d\sigma\\
&=
\int_{\T}\left|
\frac{1}{N}(1-e^{2\pi i \theta}) \sum_{n=1}^{N} e^{2\pi a_n\theta}\right|^2
\;d\sigma.
\end{align*}
Since $\ba$ is uniformly behaved, we have that 
$$
\lim_{N\to \infty}\frac{1}{N}(1-e^{2\pi i \theta})\sum_{k=1}^{N}e^{2\pi i a_{n}\theta} = 0, \quad \forall \; 0\leq \theta <1.
$$
Since 
$$
\left|
\frac{1}{N}\sum_{n=0}^{N-1}e^{2\pi i a_{n} \theta}\right|
\leq
\frac{1}{N}\sum_{k=0}^{N-1} 1=1,\quad \forall\; N\geq 1, 
$$
the dominated convergence theorem implies that 
\begin{align*}
\lim_{N\to\infty}\|S_N^{\ba}\phi_{1}\|^2_{2} &=\lim_{N\to \infty} 
\int_{\T}
\left|
\frac{1}{N}(1-e^{2\pi i\theta})\sum_{n=0}^{N-1}e^{2\pi i a_{n}\theta}\right|^2
\,d\sigma\\
&=\int_{\T} \lim_{N\to \infty}
\left|
\frac{1}{N}(1-e^{2\pi i\theta})\sum_{n=0}^{N-1}e^{2\pi i a_{n}\theta}\right|^2
\,d\sigma \\
&=\int_{\T} 0 \; d\sigma =0.
\end{align*}
This proved the claim when $\phi_{1}\in R(I-U)$.

In general, we can find a sequence $\phi_{k}\in R(I-U)$, $k=2, 3, \cdots$, such that 
$$
\lim_{k\to \infty} \| \phi_{k}-\phi_{1}\|_{2}=0. 
$$
This implies that for any $\epsilon>0$, we have a $k_{0}>1$ such that 
\begin{equation}~\label{eq1}
\|\phi_{k}-\phi_{1}\|_{2} <\frac{\epsilon}{2}, \quad \forall\; k\geq k_{0}.
\end{equation}
We have already proved that
$$
\lim_{N\to \infty} \|S_{N}^{\ba} \phi_{k_{0}}\|_{2}=0.
$$
Thus, we can find a $N_{0}>1$ such that 
\begin{equation}~\label{eq2}
\|S_{N}^{\ba} \phi_{k_{0}}\|_{2}<\frac{\epsilon}{2}, \quad \forall\; N>N_{0}.
\end{equation}
Combining (\ref{eq1}) and (\ref{eq2}), we have that for all $N>N_{0}$, 
\begin{align*}
\|S_{N}^{\ba} \phi_{1}\|_{2} &= \|S_{N}^{\ba} \phi_{k_{0}} +S_{N}^{\ba} (\phi_{1}-\phi_{k_{0}})\|_{2}
\leq \|S_{N}^{\ba} \phi_{k_{0}}\|_{2} +\|S_{N}^{\ba} (\phi_{1}-\phi_{k_{0}})\|_{2}\\
&< \frac{\epsilon}{2} +\|S_{N}^{\ba}\|_{2} \|\phi_{1}-\phi_{k_{0}}\|_{2}
\leq  \frac{\epsilon}{2} + \|\phi_{1}-\phi_{k_{0}}\|_{2} 
< \frac{\epsilon}{2}+\frac{\epsilon}{2}=\epsilon.
\end{align*}
Thus,
$$
\lim_{N\to \infty} \|S_{N}^{\ba} \phi_{1}\|_{2}=0.
$$
This completes the proof of the claim. 
\end{proof}

The claim completes the proof of the theorem. 
\end{proof}

We say $f$ is ergodic if $\nu (A)=0$ or $1$ whenever $f^{-1} (A)=A$ for $A\in {\mathcal B}$. When $f$ is ergodic,
$H_{0} =ker(I-U)$ is the space of all constant functions and 
$$
P\phi =\int_{X}\phi \; d\m: H\to H_{0}.
$$

\medskip
\begin{corollary}~\label{lmetc}
Suppose $f: X\to X$ is an invertible measure-preserving ergodic map. Then for any $\phi\in L^{2} (\m)$,
$$
\lim_{N\to \infty} \|S_{N}^{\ba} \phi -\int_{X} \phi\; d\m\|_{L^{2}(\m)}=0.
$$
\end{corollary}


The $L^{1}$-mean ergodicity fails for $\ba$-means even when $\ba$ is a uniformly behaved sequence in $\N$. 
We present several examples of uniformly behaved sequences in $\N$ that make the Birkhoff ergodic theorem fail in the setting of uniformly behaved sequences in $\N$.

First, we adapt a definition from ergodic theory to our case (see~\cite {ABJLLW,Jone}).  

\medskip
\begin{definition}~\label{defssp}
Suppose $\ba=(a_{n})_{n\in \N}$ is a sequence taking values in $\N$. We say $\ba$ has the strong sweeping out property if for every nonatomic ergodic measure-preserving dynamical system
$
(X,{\mathcal B},\mu,f)
$
and every $\varepsilon>0$, there exists a measurable set $E\in{\mathcal B}$ with $\mu (E) <\epsilon$ satisfying
$$
\limsup_{N\to \infty} S_{N}^{\ba} {\bf 1}_{E} (x) =1\quad \hbox{and}\quad  
\liminf_{N\to \infty} S_{N}^{\ba} {\bf 1}_{E} (x) =0
$$
for $\mu$-a.e. $x\in X$, where ${\bf 1}_{E}(x)$ is the characteristic function of $E$. 
\end{definition}

The following strong sweeping out criterion appears in~\cite[Corollary 1.7]{LM}. An arithmetic function $b(n)$ is said to be subpolynomial if $b(n) =o(n^{\delta})$ for all $\delta>0$. 

\medskip
\begin{lemma}
Suppose $\ba=(a_{n})_{n\in \N}$ is a sequence taking values in $\N$. If there exist increasing subpolynomial functions $b(n)$ and $p(n)$, with $p(n)=o(b(n))$
such that, for every \(\varepsilon>0\),
$$
\limsup_{N\to\infty}\frac1N
\#\left\{n\leq N:\left|a(n)-b(n)\right|>p(n)\right\}
<\varepsilon,
$$
then $\ba$ has the strong sweeping out property.
\end{lemma}

Loyd~\cite{Lo} proved that the prime Omega sequence ${\bf \Omega} =(\Omega(n))_{n\in \N}$ has the strong sweeping out property. Thus, we have that 
 
\medskip
\begin{theorem}[Loyd]~\label{thm:loyd}
Suppose $\ba=(a_{n})_{n\in \N}$ for $a_{n}=1+\Omega (n)$. Then $\ba$ is uniformly behaved in $\N$.
For every nonatomic ergodic measure-preserving dynamical system
$
(X,{\mathcal B},\mu,f),
$
there is a function $\phi \in L^1(X,\mu)$ such that $\ba$-means $\{ S_{N}^{\ba}\phi\}_{N=1}^{\infty}$ 
does not converge for $\mu$-almost every $x\in X$. 
\end{theorem}

Theorem~\ref{thm:sdub} in Section~\ref{sec:7} says that the sum $s_{q}(n)$ of digits of $n$ base $q$ expansion gives a uniformly behaved sequence ${\bf s}_{q}$ in $\N$. Here we prove that this sequence has the strong sweeping out property. 

\medskip
\begin{lemma}~\label{sdswp}
Let ${\bf s}_{q}$ be the sequence in Section~\ref{sec:7}. Then it has the strong sweeping-out property.
\end{lemma}

\begin{proof}
Take $c_{q}=(q-1)/2$. For any $n\geq q$, let $b(n) =c_{q} \log_{q}n$. Then $b(n)$ is a sub-polynomial function. Let $p(n) =(\log_{q} n)^{3/4}=o(b(n))$. 

For any $j\geq 1$, consider $A_{j} =\{ 0, 1, \cdots, q^{j}-1\}$. Consider $n$ as a uniformly distributed random integer in $A_{j}$. Let
$$
n =l_{0} +l_{1} q +\cdots +l_{k} q^{j} +\cdots + l_{j-1} q^{j-1}.
$$
Then $\{l_{k}\}_{k=0}^{j-1}$ are $j$ uniformly distributed random integers in $\{0, 1, \cdots q\}$. 
The means and the variance of $k_{k}$ are  
$$
{\mathbb E} (l_{k}) =\frac{q-1}{2}=c_{q} \quad \hbox{and}\quad \hbox{Var}(l_{k}) =\frac{q^{2}-1}{2}.
$$
This implies that the mean and the variance of $n$ are 
$$
{\mathbb E} (s_{q}(n)) =c_{q}j \quad \hbox{and}\quad \hbox{Var}(s_{q}(n) =\frac{q^{2}-1}{12}j.
$$
Chebyshev's inequality implies that 
$$
\frac{\#\Big\{ 0\leq n<q^{j}\;|\; |s_{q}(n) -c_{q}j| > \frac{1}{2} j^{\frac{3}{4}}\Big\}}{q^{j}}\leq \frac{\hbox{Var}(s_{q}(n)}{(\frac{1}{2} j^{\frac{3}{4}})^{2}} = \frac{\frac{q^{2}-1}{12}j}{\frac{1}{4} j^{\frac{3}{2}}}=\frac{q^{2}-1}{3\sqrt{j}}.
$$
That is,
\begin{equation}~\label{inq}
\#\Big\{ 0\leq n<q^{j}\;|\; |s_{q}(n) -c_{q}j| > \frac{1}{2} j^{\frac{3}{4}}\Big\}\leq q^{j} \frac{q^{2}-1}{3\sqrt{j}}.
\end{equation}

When $q^{j-1}\leq n <q^{j}$,
$$
|b(n)-c_{q}j| =c_q |log_{q}n_{j}-j| \leq c_{q}
$$
and 
$$
p(n) =(\log_{q} n )^{\frac{3}{4}} \geq (j-1)^{\frac{3}{4}}.
$$
This implies that we have a $J_{0}>0$ such that, for any $j\geq j_{0}$,
$$
p(n) - |b(n)-c_{q}j| \geq (j-1)^{\frac{3}{4}} -c_{q} \geq \frac{1}{2} j^{\frac{3}{4}}.
$$
For 
$$
(j-1)^{\frac{3}{4}} =p(n)\leq |s_{q}(n) -b(n) |\leq |s_{q}(n) -c_{q}j| +|c_{q}-b(n)| \leq  |s_{q}(n) -c_{q}j|+c_{q}, 
$$
we have that
$$
|s_{q}(n) -c_{q}j| \geq \frac{1}{2} j^{\frac{3}{4}}. 
$$
Now inequality (\ref{inq} implies that 
$$
\#\Big\{ q^{j-1}\leq n<q^{j}\;|\; |s_{q}(n) -b(n)| > p(n) \Big\}\leq q^{j} \frac{q^{2}-1}{3\sqrt{j}}.
$$

For any $N>J_{0}=q^{j_{0}}$, let $J\geq 0$ be an integer such that $q^{J-1}\leq N<q^{J}$. Then we have that
\begin{align*}~\label{inq}
& \#\Big\{ J_{0}\leq n<N\;|\; |s_{q}(n) -b(n)| > p(n) \Big\}\\
\leq & \sum_{j=j_{0}}^{J}  \#\Big\{ q^{j-1}\leq n<q^{j}\;|\; |s_{q}(n) -b(n)| > p(n) \Big\}\\
\leq & C \sum_{j=j_{0}}^{J} \frac{q^{j}}{\sqrt{j}},
\end{align*}
where $C>0$ is a constant. 

Let 
$$
I= \sum_{j=j_{0}}^{\frac{J}{2}} \frac{q^{j}}{\sqrt{j}} \quad \hbox{and}\quad II= \sum_{j=\frac{J}{2}+1}^{J} \frac{q^{j}}{\sqrt{j}}. 
$$
For $j_{0}\leq j\leq J/2$, since $q^{j}/\sqrt{j} \leq q^{J/2}$, 
$$
I\leq \frac{Jq^{J/2}}{2}.
$$
For $J/2+1\leq j\leq J$, since $1/\sqrt{j} \leq 1/\sqrt{J/2}$, 
$$
II\leq \sum_{j=J/2+1}^{J} \frac{q^{j}}{\sqrt{J/2}} = \frac{\sqrt{2}}{\sqrt{J}} \frac{q^{J+1}-1}{q-1}.
$$
Thus, as $N\to \infty$,
$$
\frac{I}{N}, \frac{II}{N} \to 0.
$$
Therefore, we have 
$$
\lim_{N\to \infty} \frac{1}{N} \#\Big\{ 1\leq n<N\;|\; |s_{q}(n) -b(n)| > p(n) \Big\}=0.
$$
This implies that ${\bf s}_{q}$ has the strong sweeping out property. 
\end{proof}

Lemma~\ref{sdswp} and Theorem~\ref{thm:sdub} yield the following consequence. 

\medskip
\begin{theorem}~\label{thm:sdcor}
Suppose $\ba=(a_{n})_{n\in \N}$ for $a_{n}=1+s_{q}(n)$. Then $\ba$ is uniformly behaved in $\N$.
For every non-atomic probability space $(X, \B, \m)$ and for every invertible measure-preserving map $f:X\to X$, there is a function $\phi \in L^1(X,\mu)$ such that $\ba$-means $S_{N}^{\ba}\phi$ 
does not converge for $\mu$-almost every $x\in X$. 
\end{theorem}

\begin{proof}
Since ${\bf s}_{q}$ has the strong sweeping out property, for every $\epsilon >0$, we have a measurbale set $E\in \B$ with $0<\mu(E) <\epsilon$ such that 
$$
\limsup_{N\to \infty} S_{N}^{{\bf s}_{q}} {\bf 1}_{E} (x) =1\quad \hbox{and}\quad  
\liminf_{N\to \infty} S_{N}^{{\bf s}_{q}} {\bf 1}_{E} (x) =0
$$
for $\mu$-a.e. $x\in X$. 

Let $B=f(E)$ and $\phi={\bf 1}_B$. Since $f$ is invertible and measure-preserving and $\mu (B) \in (0,1)$ and $\phi\in L^\infty(\mu)\subset L^1(\mu)$. For every integer $m\geq 0$,
$$
\one_B(f^{m+1}x)=\one_E(f^m x), \quad \hbox{$\mu$-a.e. $x\in X$}.
$$
Therefore, for $\mu$-a.e. $x\in X$,
$$
S_{N}^{\ba}\phi (x) =\frac{1}{N}\sum_{n=1}^{N}\phi (f^{a_n}x) =
\frac{1}{N}\sum_{n=1}^{N}\one_B(f^{1+s_{q}(n)}x) =
\frac{1}{N}\sum_{n=1}^{N}\one_A(f^{s_{q}(n)}x).
$$
The strong sweeping out property implies that 
$$
\limsup_{N\to \infty} S_{N}^{\ba} \phi (x) =1\quad \hbox{and}\quad  
\liminf_{N\to \infty} S_{N}^{\ba} \phi (x) =0
$$
for $\mu$-a.e. $x\in X$. Thus, the $L^{1}$-mean ergodic theorem fails for $\ba$.
\end{proof}

The sequences ${\bf s}_{q}$ like ${\bf \Omega}$ is not a subsequences of $\N$. In Section~\ref{sec:5}, we construct an example of a uniformly behaved subsequence in $\N$ (Example~\ref{exam:3}). For this example, we can get the same conclusion as in Theorem~\ref{thm:sdcor}. The following result is adapted from Bellow, Jones, and Rosenblatt's work (see~\cite[Corollary 5]{BJR}).

\medskip
\begin{lemma}[\cite{BJR}]\label{thm:BJR-moving}
Let $r>1$, let $b_k=\lfloor r^k\rfloor$, and let $(\ell_k)_{k\geq 1}$ be a non-decreasing sequence of positive integers such that
$$
\ell_k\to\infty
\qquad\text{and}\qquad
\frac{\ell_k}{b_k}\to 0 .
$$
Then the moving averages
$$
M_k \phi (x)
=
\frac{1}{\ell_k}\sum_{j=0}^{\ell_k-1}\phi (f^{b_k+j}x)
$$
have a property similar to the strong sweeping out property. More precisely, for every non-atomic ergodic measure-preserving dynamical system $(X,\B,\mu, f)$ and  every $\varepsilon>0$, there is a measurable set $E\in\B$ with $\mu(E)<\varepsilon$ such that
$$
\limsup_{k\to\infty}
\frac{1}{\ell_k}\sum_{j=0}^{\ell_k-1}\one_E(f^{b_k+j}x)=1
$$
and
$$
\liminf_{k\to\infty}
\frac{1}{\ell_k}\sum_{j=0}^{\ell_k-1}\one_E(f^{b_k+j}x)=0
$$
for $\mu$-almost every $x\in X$.
\end{lemma}

\medskip
\begin{theorem}~\label{thm:ince}
Suppose $\widetilde{\ba}$ is the uniformly behaved sequence in Example~\ref{exam:3}. 
Suppose $(X,\B,\mu,f)$ is a non-atomic ergodic measure-preserving dynamical system. Then there is a $\phi\in L^{1}(\mu)$ such that $\widetilde{\ba}$-mean $S_{N}^{\widetilde{\ba}}\phi$ 
does not converge for $\mu$-almost every $x\in X$. 
\end{theorem}

\begin{proof}
Since
$$
\ell_k=3^k=o(8^k)=o(b_k),
$$
we can apply Lemma~\ref{thm:BJR-moving} to the moving averages over the blocks $I_k$.  
Let $E\in\B$ be the set in Lemma~\ref{thm:BJR-moving} and let 
$$
B_k(x)
=
\frac{1}{\ell_k}
\sum_{j=0}^{\ell_k-1}\one_E(T^{b_k+j}x).
$$
Lemma~\ref{thm:BJR-moving} says that 
for $\mu$-a.e. $x\in X$,
$$
\limsup_{k\to\infty}
B_k(x)=1
$$
and
$$
\liminf_{k\to\infty}
B_k(x)=0,
$$

Take $\phi =\one_{E}\in L^{\infty}(\mu)\subset L^{1}(\mu)$ and consider 
$$
S_N^{\widetilde{\ba}} \phi (x)=
\frac{1}{N}\sum_{n=1}^{N}\phi (f^{a_n}x).
$$
If $N=L_{K}$ is the endpoint of the block $I_{K}$, we have that 
$$
S_{N}^{\widetilde{\ba}}\phi (x)
=
\frac{1}{L_K}
\sum_{k=1}^{K}
\sum_{j=0}^{\ell_k-1}\phi (f^{b_k+j}x).
$$
Equivalently,
$$
S_{N}^{\widetilde{\ba}}\phi(x)
=
\frac{L_{K-1}}{L_K}S_{L_{K-1}}^{\ba}\phi (x)
+
\frac{\ell_K}{L_K}B_K(x).
$$
Since 
$$
\lim_{K\to \infty} \frac{\ell_K}{L_K}
=\lim_{K\to \infty}
\frac{3^K}{3(3^K-1)/2}=
\frac{2}{3}
$$
and since $0\leq S_{L_{K-1}}^{\widetilde{\ba}} \phi (x)\leq 1$ and $0\leq B_K(x)\leq 1$, 
from $\limsup B_K(x)=1$, we get 
$$
\limsup_{K\to\infty}S_{L_K}^{\widetilde{\ba}}\phi (x)
\geq
\frac{2}{3},
$$
and from $\liminf B_K(x)=0$, we get 
$$
\liminf_{K\to\infty}S_{L_K}^{\widetilde{\ba}}(x)
\leq
\frac{1}{3}.
$$
Thus the sequence $(S_{L_K}^{\widetilde{\ba}}(x))_{K\geq 1}$ does not converge for $\mu$-a.e. $x\in X$.  
Hence the sequence $(S_N^{\widetilde{\ba}}\phi (x))_{N\geq 1}$ cannot converge for $\mu$-a.e. $x\in X$. 
\end{proof}

\section{\bf Uniform Ergodicity for \texorpdfstring{$\ba$}{alpha}-Means}\label{sec:3}

In this section, we study the uniform ergodicity for $\ba$-means. Therefore, we assume that $X$ is a compact metric space with metric $d(\cdot, \cdot)$ and that $f: X\to X$ is continuous. 

Suppose ${\mathcal B}$ is the Borel set generated by all open sets in $X$. A probabilty measure $\m$ on $(X, {\mathcal B})$ is called $f$-invariant if
$$
\m (f^{-1} (A)) =\m (A), \quad \forall\; A\in {\mathcal B}.
$$
The Krylov–Bogolyubov theorem states that there exists at least one $f$-invariant probability measure $\m$. Thus, we have a probability space $(X, {\mathcal B}, \m)$ and a measure-preserving map $f$. 

All $f$-invariant probability measures form a non-empty, convex, 
and weakly compact metrizable set ${\mathcal M}(f)$. 
A measure $\m\in {\mathcal M}(f)$ is ergodic if $\m(A)=0$ or $1$ whenever $f^{-1} (A)=A$. 
Let $\mathcal{EM}(f)$ be the set of all ergodic $f$-invariant probability measures 
that are extremal points of $ \mathcal {M}(f)$. We say $f$ is uniquely ergodic if
$$
\# ({\mathcal M}(f)) =\# (\mathcal{EM}(f))=1.
$$

A set \( Y \subseteq X \) is called $f$-minimal if for 
every \( x \in Y \),
\[
Y = \overline{\{f^n(x)\}_{n \in \{0\} \cup \N}}.
\]
If $f$ is uniquely ergodic and $\mu$ is the unique $f$-invariant ergodic probability measure, 
let $Y=\hbox{supp}(\mu)$, then $f: Y\to Y$ is minimal. 



 
\medskip
\begin{definition}~\label{amls}
Suppose $\ba =(a_n)_{n\in \N}$ is a sequence taking values in $\N$.  We say $f$ is $\ba$-mean Lyapunov stable (abbreviated $\ba$-MLS) if for every $\epsilon > 0$, there is a 
$\delta > 0$ such that for any $x,y\in X$ with $d(x,y)<\delta$, 
\begin{equation}~\label{a-density}
 \limsup_{N\to \infty}\frac{\#(\{1\leq n\leq N \;|\; d(f^{a_{n}} x,f^{a_{n}}y) \geq \epsilon\})}{N} <\epsilon. 
\end{equation}
\end{definition}

When $\ba =(n)_{n\in \N}$ is the sequence of all natural numbers, $\ba$-MLS is the mean Lyapunov stable (abbreviated MLS) defined in~\cite{Fo}.
Define the $\ba$-Besicovitch pseudometric
\[
d_B^{\ba}(x,y)=\limsup_{N\to\infty}
\frac{1}{N} \sum_{n=1}^{N}d(f^{a_{n}}x,f^{a_{n}}y).
\]

\medskip
\begin{definition}~\label{amecd}
Suppose $\ba =(a_n)_{n\in \N}$ is a sequence taking values in $\N$.  We say $f$ is $\ba$-mean equi-continuous if for any $\epsilon>0$, there is a $\delta>0$ such that for any $x,y\in X$ with $d(x, y) <\delta$,
\begin{equation}~\label{a-meanequi}
d_{B}^{\ba} (x, y)<\epsilon.
\end{equation}
\end{definition}

\medskip
\begin{lemma}~\label{amec}
Suppose $\ba =(a_n)_{n\in \N}$ is the sequence taking values in $\N$. Then $f$ is $\ba$-MLS if and only if $f$ is $\ba$-mean equi-continuous.
\end{lemma}

\begin{proof}
Since \(X\) is compact, let
\[
M=\max\{1,\operatorname{diam}(X)\}<\infty.
\]

For any \(\tau>0\) and $N>1$, define
\[
E_{\tau,N}^{\ba}=E_{\tau, N}^{\ba} (x,y)=\{1\leq n\leq N\;|\; d(f^{a_{n}}x,f^{a_{n}}y)\geq \tau\}.
\]

Suppose $f$ is $\ba$-MLS. Given \(\epsilon>0\), set
\[
\tau=\frac{\varepsilon}{M+1}.
\]
There exists \(\delta>0\) such that whenever $x,y\in X$ with \(d(x,y)<\delta\),
\[
\limsup_{N\to \infty}\frac{\#(E_{\tau, N})}{N}<\tau.
\]
Then
\[
\begin{aligned}
\frac{1}{N}\sum_{n=1}^{N}d(f^{a_{n}}x,f^{a_{n}}y)
&=\frac{1}{N} \sum_{\substack{1\leq n\leq N\\n\notin E_{\tau,N}^{\ba}}} d(f^{a_{n}}x,f^{a_{n}}y)\\
&+\frac{1}{N}\sum_{\substack{1\leq n\leq N\\n\in E_{\tau, N}^{\ba}}}
d(f^{a_{n}}x,f^{a_{n}}y)\\
&\leq \tau+
M\frac{\#(E_{\tau, N}^{\ba})}{N}.
\end{aligned}
\]
This implies that 
\[
\begin{aligned}
d_B^{\ba}(x,y)&=\limsup_{N\to\infty}
\frac1N\sum_{n=1}^{N}d(f^{a_{n}}x,f^{a_{n}}y)\\
&\leq \tau+M\limsup_{N\to \infty}\frac{\#(E_{\tau, N}^{\ba})}{N} \\
&<(M+1)\tau <\epsilon.
\end{aligned}
\]
Therefore, $f$ is $\ba$-mean equi-continuous.

Suppose that \(f\) is $\ba$-mean equi-continuous.
Given \(\epsilon>0\), there exists \(\delta>0\) such that whenever $x,y\in X$ with \(d(x,y)<\delta\),
\[
\limsup_{N\to\infty}
\frac1N\sum_{n=0}^{N-1}d(f^{a_{n}}x,f^{a_{n}}y)
<\epsilon^2.
\]
Let
\[
E_{\epsilon, N}^{\ba}=E_{\epsilon,N}^{\ba}(x,y)
=\{1\leq n\leq N\;|\; d(f^{a_{n}}x,f^{a_{n}}y)\geq\varepsilon\}.
\]
Then
\[
\begin{aligned}
\epsilon\frac{\#(E_{\epsilon, N}^{\ba})}{N}&\leq\frac{1}{N}
\sum_{\substack{1\leq n\leq N\\n\in E_{\epsilon, N}^{\ba}}} d(f^{a_{n}}x,f^{a_{n}}y)\\
&\leq\frac1N\sum_{n=0}^{N-1}d(f^{a_{n}}x,f^{a_{n}}y).
\end{aligned}
\]
This implies that 
\[
\begin{aligned}
\limsup_{N\to \infty}\frac{\#(E_\epsilon)}{N}
\leq\frac{1}{\epsilon}
\limsup_{N\to\infty}
\frac{1}{N}\sum_{n=1}^{N}d(f^{a_{n}}x,f^{a_{n}}y)<\frac{\epsilon^2}{\epsilon}=\epsilon.
\end{aligned}
\]
Therefore, \(f\) is $\ba$-MLS.
\end{proof}

Let $C(X)$ denote the space of all continuous functions $\phi$ on $X$ with the maximal norm, 
$\|\phi\| =\max_{x\in X} |\phi (x) |$. Suppose $\ba$ is a sequence taking values in $\N$. For any $\phi\in C(X)$, consider $\ba$-means $S_{N}^{\ba} \phi$ defined in (\ref{amean}).
. 

\medskip
\begin{lemma}~\label{eqc}
Suppose $f$ is $\ba$-MLS on $X$ and $\phi\in C(X)$. Then 
for every $\epsilon>0$, there is $\delta>0$ such that for all $x, y\in X$ with $d(x, y) <\epsilon$, 
$$
\limsup_{N\to \infty} |S_{N}^{\ba} \phi (x) -S_{N}^{\ba}\phi (y)| < \epsilon.
$$
\end{lemma}

\begin{proof} 
It is clear if $\phi\equiv 0$. So we assume that  $\|\phi\|>0$.

Since $\phi$ is uniformly continuous on $X$, for any $\epsilon >0$ there exists $\delta >0$ such that for any $x, y\in X$ with $d(x, y)< \delta$, 
$$
 |\phi(x)- \phi(y)|<\frac{\epsilon}{2}.
$$
Take 
$\delta<\frac{\epsilon}{4\|\phi\|}$.
For any $x, y\in X$ and $\delta>0$, define
$$
E_{\delta, N}^{\ba}=E_{\delta, N}^{\ba}(x, y)=\{ 1\leq n\leq N\;|\; d(f^{a_{n}}x, f^{a_{n}}y) \geq\delta\}.
$$
Since $f$ is $\ba$-MLS, we have $0<\eta<\delta$ such that for any $x, y\in X$ with $d(x, y)<\eta$,
$$
\limsup_{N\to \infty}\frac{\#(E_{\delta, N}^{\ba})}{N} < \delta.
$$
For $d(x, y)<\eta<\delta$, 
\begin{align*}
|S_{N}^{\ba}\phi(x) - S_{N}^{\ba} \phi(y)|
&\leq \frac{1}{N} \sum_{\substack{1\leq n\leq N\\n\not\in E_{\delta, N}^{\ba}}} |\phi (f^{a_n} x)-\phi (f^{a_{n}}y)| \\
&+\frac{1}{N} \sum_{\substack{1\leq n\leq N\\n\in E_{\delta, N}^{\ba}}} |\phi (f^{a_n} (x))-\phi (f^{a_{n}}(y))|\\
&< \frac{\epsilon}{2} + 2\|\phi\| \frac{\# (E_{\delta, N}^{\ba})}{N}.
\end{align*}
Therefore,
\begin{align*}
\limsup_{N\to \infty} |S_{N}^{\ba} \phi (x) -S_{N}^{\ba}\phi (y)| &\leq \frac{\epsilon}{2} + 2\|\phi\| \limsup_{N\to \infty} \frac{\# (E_{\delta, N}^{\ba})}{N}\\
&\leq \frac{\epsilon}{2} +2\|\phi\| \delta
\leq \frac{\epsilon}{2} +\frac{\epsilon}{2}=\epsilon.
\end{align*} 
We have completed the proof.
\end{proof}

When $a_{n}=n$, $\ba$-means $S_{N}^{\ba}\phi$ become the Cesaro means $S_{N}\phi$. We have a stronger result, stated as an inequality in~\cite[Proposition 6, Equation (12)]{FJ}. However, the proof of this inequality contains a gap. Our stronger result below closes the gap. 

\medskip
\begin{lemma}~\label{eqcc}
Suppose $f$ is MLS on $X$ and $\phi\in C(X)$. Then 
$\{S_{N}\phi\}_{N\in \N}$ is an equi-continuous family in $C(X)$.
\end{lemma}

\begin{proof}
Consider the Besicovitch pseudo-metric on $X\times X$,
\[
d_B(x,y)=\limsup_{N\to\infty}
\frac{1}{N} \sum_{n=1}^{N}d(f^{n}x,f^{n}y).
\]
It is $f$-invariant since 
$$
d_{B} (fx, fy) =d_{B}(x, y), \quad \forall\; (x, y) \in X\times X. 
$$
Lemma~\ref{amec} also implies that 
$$
\lim_{z\to x, y\to x} d_{B} (z,w) =d_{B} (x, x) =0, \quad \forall\; x\in X.
$$
This implies $d_{B}(\cdot, \cdot)$ is a continuous function on $X\times X$ since 
$$
|d_{B} (x, y) -d(z, w)| \leq |d_{B}(x, z)| +d_{B} (y, w)|.
$$

First, we prove a stronger assertion than Lemma~\ref{amec} when $a_{n}=n$ that, for every \(\varepsilon>0\), there exists \(\delta>0\) such that whenever 
\(d(x,y)<\delta\),
\[
\sup_{N\geq1}\frac1N
\sum_{n=1}^{N}d(f^nx,f^ny)<\varepsilon.
\]
We prove this assertion by contradiction. 

Suppose, by contradiction, that this assertion is false. Then there exist \(\varepsilon_0>0\), sequences \(x_k,y_k\in X\), and positive integers \(N_k\) such that
\[
d(x_k,y_k)\longrightarrow 0, \quad \hbox{as $k\to \infty$},
\]
but
\[
\frac1{N_k}\sum_{n=1}^{N_k}
d(f^nx_k,f^ny_k)\geq\varepsilon_0, \quad \forall\; k\geq 1. 
\]
Since $X$ is compact, by passing to a subsequence, we may assume
\[
x_k\to x,\qquad y_k\to x,\qquad N_k\to\infty, \quad \hbox{as $k\to \infty$}.
\]

Consider the product system
\[
F=f\times f:X\times X\to X\times X
\]
and the continuous function \(g(u,v)=d(u,v)\).
Define the probability measures on $X\times X$,
\[
\nu_k=\frac1{N_k}\sum_{n=1}^{N_k}
\delta_{(f^nx_k,f^ny_k)}.
\]
Passing to a further subsequence, assume that
\[
\nu_k\rightarrow\nu, \quad \hbox{as $k\to \infty$}
\]
in the weak-* topology. 
Then \(\nu\) is \(F\)-invariant and
\begin{equation}~\label{pos}
\int_{X\times X}g\,d\nu=\lim_{k\to \infty} \int_{X\times X}g\,d\nu_{k}= \lim_{k\to \infty} \frac1{N_k}\sum_{n=1}^{N_k}
d(f^nx_k,f^ny_k)
\geq\varepsilon_0.
\end{equation}

Since \(d_{B}\) is continuous and \(f\)-invariant,
\[
\begin{aligned}
\int_{X\times X}d_{B}\,d\nu
&=\lim_{k\to\infty}\int_{X\times X}d_{B}\,d\nu_k\\
&=\lim_{k\to\infty}\frac1{N_k}
\sum_{n=1}^{N_k}d_{B} (f^nx_k,f^ny_k)\\
&=\lim_{k\to\infty}d_{B}(x_k,y_k)\\
&=0.
\end{aligned}
\]
Since \(d_{B} \geq0\), it follows that
\[
d_{B}(u,v)=0, 
\quad\text{for }\nu\text{-a.e. }(u,v)\in X\times X.
\]
By the definition of \(d_{B}\),
\[
\lim_{N\to\infty}\frac1N
\sum_{n=1}^{N}g(F^n(u,v))=d_{B}(u, v)=0 \quad \hbox{for \(\nu\)-a.e. \((u,v)\in X\times X\)}.
\]
Since \(\nu\) is \(F\)-invariant, for every \(N\geq1\),
\[
\begin{aligned}
\int_{X\times X}g\,d\nu
&=\frac1N\sum_{n=1}^{N}
\int_{X\times X}g\circ F^n\,d\nu\\
&=\int_{X\times X}
\frac1N\sum_{n=1}^{N}g\circ F^n\,d\nu.
\end{aligned}
\]
Since 
$$
0\leq \frac{1}{N}\sum_{n=1}^{N}g\circ F^n \leq \|g\| =\max_{(u,v)\in X\times X} g(u,v) <\infty, \quad \forall N\geq 1,
$$
the dominated convergence theorem implies that 
\begin{align*}
\int_{X\times X}g\,d\nu &=\lim_{N\to \infty} \int_{X\times X} \frac{1}{N}\sum_{n=1}^{N} g\circ F^n\,d\nu\\
&=\int_{X\times X} \lim_{N\to \infty} \frac{1}{N}\sum_{n=1}^{N} g\circ F^n\,d\nu \\
&=\int_{X\times X} d_{B} \;d\nu =\int_{X\times X} 0 \;d\nu=0. 
\end{align*}
This contradicts to (\ref{pos}). The contradiction proves the assertion. 

Now we can complete the proof of the lemma. 
Let
\(
M=\max\{1,\|\phi\|\}.
\)
Given \(\varepsilon>0\), by uniform continuity of \(\phi\), there exists \(r>0\) such that whenever $u,v\in X$ with 
\(d(u,v)<r\), 
\[
|\phi(u)-\phi(v)|<\frac{\varepsilon}{2}.
\]
By the assertion, there exists \(\delta>0\) such that whenever $x, y\in X$ with \(d(x,y)<\delta\),
\[
\sup_{N\geq1}\frac1N
\sum_{n=1}^{N}d(f^nx,f^ny)
<\frac{r\varepsilon}{4M}.
\]

For every \(N\geq1\), let
\[
E_{\tau,N}=E_{\tau,N}(x,y)=\{1\leq n\leq N\;|\;
d(f^nx,f^ny)\geq r\}.
\]

Then
\[
\frac{\#(E_{\tau,N})}{N}
\leq\frac1{rN}\sum_{n=1}^{N}
d(f^nx,f^ny)
<\frac{\varepsilon}{4M}.
\]
Consequently,
\[
\begin{aligned}
|S_N\phi(x)-S_N\phi(y)|
&\leq\frac1N\sum_{n=1}^{N}
|\phi(f^nx)-\phi(f^ny)|\\
&=\frac{1}{N}\sum_{\substack{1\leq n\leq N\\ n\not\in E_{\tau,N}}}
|\phi(f^nx)-\phi(f^ny)| +\frac{1}{N}\sum_{\substack{1\leq n\leq N\\ n\in E_{\tau,N}}}
|\phi(f^nx)-\phi(f^ny)| \\
&\leq\frac{\varepsilon}{2}
+2M\frac{\#(E_{\tau,N})}{N}\leq \frac{\varepsilon}{2}+\frac{\varepsilon}{2}<\varepsilon.
\end{aligned}
\]
Since \(\delta\) is independent of \(N\), the family \(\{S_N\phi\}_{N\in \N}\) is equi-continuous.
\end{proof}

\begin{remark}
Lemma~\ref{eqcc} does not hold for the family $\{S_{N}^{\ba}\phi\}_{N\in \N}$ in general even when ${\ba}$ is a uniformly behaved sequence. This makes the following result more important.
\end{remark}

We are ready to prove one of our main results, Theorem A, by proving the following theorem. 

Suppose $\m$ is an $f$-invariant probability measure. 
Let $Y=\hbox{supp}(\m)$.

\medskip
\begin{theorem}~\label{thm:uet1}
Suppose $\ba$ is a uniformly behaved sequence in $\N$ and 
suppose $f: Y\to Y$ is an invertible $\ba$-MLS map. Then, for any $\phi\in C(Y)$ and any $x\in Y$,
$$
\lim_{N\to \infty} S_{N}^{\ba}\phi (x) = P\phi (x).
$$  
The convergence is uniform on $Y$.
\end{theorem}

\begin{proof}
From Theorem~\ref{thm:l2}, we know
$$
\lim_{k\to \infty} \|S_{N}^{\ba} \phi -P\phi\|_{L^{2}(\nu)}=0.
$$
This implies that any subsequence has a $\mu$-a.e. convergent subsequence, denoted as 
$\{S_{N_{k}}^{\ba}\phi\}_{k=1}^{\infty}$. That is, we have a subset $Y_{0}\subseteq Y$ with $\mu (Y_{0})=1$ and a function $g$ defined on $Y_{0}$ such that 
$$
\lim_{k\to \infty} S_{N_{k}}^{\ba}\phi (x) =g(x), \quad \forall x\in Y_{0}.
$$
Lemma~\ref{eqc} implies that $g$ is uniformly continuous on $Y_{0}$. Thus, it extends to a continuous function on $Y=\overline{Y_{0}}$, which we still denote by $g$. 

Any two such functions $g_{1}$ and $g_{2}$ agree on a dense subset of $Y$, thus, $g_{1}=g_{2}$ on $Y$. They also agree with $P\phi$ on a dense subset of $Y$; thus, we can extend $P\phi$ to a unique continuous function on $Y$, which we still denote as $P\phi$.

Suppose $\{S_{N}^{\ba}\phi\}_{N=1}^{\infty}$ does not uniformly convergent to $P\phi$ on $Y$. Then there are an $\epsilon_{0}>0$, a sequence $\{x_{k}\}_{k=1}^{\infty}$ of points in $Y$, and a subsequence $\{ S_{N_{l}}^{\ba} \phi \}_{l=1}^{\infty}$ such that
$$
|S_{N_{l}}^{\ba} \phi (x_{k}) -P\phi (x_{k})|\geq 3\epsilon_{0}, \quad \forall\; k\geq 1, \; l\geq 1.
$$
Since $Y$ is compact, $\{x_{k}\}_{k=1}^{\infty}$ has a convergent subsequence, which we still denote as $\{x_{k}\}_{k=1}^{\infty}$. Let
$$
x=\lim_{k\to \infty} x_{k}\in Y.
$$
Then 
\begin{equation}~\label{unifcon}
|S_{N_{l}}^{\ba} \phi (x) -P\phi (x)|\geq 3\epsilon_{0}, \quad \forall\;  l\geq 1.
\end{equation}

For the subsequence $\{ S_{N_{l}}^{\ba} \phi \}_{l=1}^{\infty}$, we have $\mu$-a.e. convergent subsequence, which we still denote as $\{S_{N_{l}}^{\ba} \phi \}_{l=1}^{\infty}$. Thus, we have subset $Y_{1}\subseteq Y$ such that $\mu(Y_{1})=1$ and 
$$
\lim_{l\to \infty} S_{N_{l}}^{\ba} \phi (y) =P\phi (y), \quad \forall y\in Y_{1}.
$$

For the given $\epsilon_{0}$, Lemma~\ref{eqc} implies that we have a $\delta>0$ such that for any $y,z\in Y$ with $d(y,z)<\delta$,
$$
\limsup_{l\to \infty} |S_{N_{l}}^{\ba} \phi (z) -S_{N_{l}}^{\ba} \phi (y)|<\epsilon_{0}
$$
and 
$$
|P\phi (y)-P\phi(z)|<\epsilon_{0}.
$$
Since $Y_{1}$ is dense in $Y$, we can take $z=x$ and $y\in Y_{1}$ such that $d(y,x)<\delta$. Then
\begin{align*}
\limsup_{l\to \infty} |S_{N_{l}}^{\ba} \phi (x) -P\phi (x)|&\leq  \limsup_{l\to \infty} |S_{N_{l}}^{\ba} \phi (x) -S_{N_{l}}^{\ba} \phi (y)|\\ 
&+\limsup_{l\to \infty} |S_{N_{l}}^{\ba} \phi (y)-P\phi (y)|\\ 
&+\limsup_{l\to \infty} |P\phi (y)-P\phi (x)|\\
&<\epsilon_{0}+0+\epsilon_{0} =2\epsilon_{0}.
\end{align*}
This contradicts (\ref{unifcon}). The contradiction implies that
$$
\lim_{N\to \infty} S_{N}^{\ba}\phi (x) = P\phi (x),\quad  \hbox{uniformly on $x\in Y$}.
$$  
This completes the proof.
\end{proof}

\medskip
\begin{definition}~\label{amma}
Suppose $Y$ is a closed subset of $X$.  A point $x\in X$ is said to be meanly attracted to $Y$ along $\ba$ if for any $\epsilon >0$, there is a point $z=z_{\epsilon, x}\in Y$ 
such that
$$
\limsup_{N\to\infty} \frac{1}{N} \sum_{n=1}^{N} d(f^{a_{n}} x, f^{a_{n}} z) <\epsilon.
$$
The {\em basin of mean attraction} of $Y$ along $\ba$, denoted as $\hbox{\rm Basin}_{\ba}(Y)$, is the set of all
points $x\in X$ which are meanly attracted to $Y$ along $\ba$. 
\end{definition}

We prove Corollary A by proving the following corollary. 

\medskip
\begin{corollary}~\label{cor:uet2}
In addition to the assumption in Theorem~\ref{thm:uet1}, suppose $\m\in \mathcal{EM}(f)$. Then for any $\phi\in C(X)$ and any $x\in \hbox{\rm Basin}_{\ba}(Y)$,
$$
\lim_{N\to \infty} S_{N}^{\ba}\phi (x) = \int_{X}\phi\;d\m.
$$  
The convergence is uniform on $Y$. 
\end{corollary}

\begin{proof}
Since $\m$ is ergodic, $P\phi (x) =\int_{X}\phi \; d\m=\int_{Y} \phi \; d\m$ is a constant function. We use $L$ to denote this constant.  

The corollary is true if $\phi\equiv 0$. So we assume $\|\phi\|>0$. 

For every $\epsilon >0$,  
since $\phi$ is uniformly continuous on $X$, we have a $\delta>0$ such that for any $w, y\in X$ with $d(w,y)<\delta$,
$$
|\phi (w)-\phi(y)| <\frac{\epsilon}{4}.
$$
Set $\delta <\min\{\frac{\epsilon}{2}, \frac{\epsilon}{8\|\phi\|}\}$

Given any point $x\in \hbox{\rm Basin}_{\ba}(Y)$. We have a point $z\in Y$ such that
$$
\limsup_{N\to\infty} \frac{1}{N} \sum_{n=1}^{N} d(f^{a_{n}} x, f^{a_{n}} z) <\frac{\delta^{2}}{2}.
$$
Let 
$$
E_{\delta, N}^{\ba}=E_{\delta,N}^{\ba}(x,z)=\{ 1\leq n\leq N \mid d(f^{a_{n}}(x), f^{a_{n}}(z)) \geq \delta\}.
$$
Then, 
\begin{align*}
\delta \frac{\#(E_{\delta,N}^{\ba})}{N} &\leq 
\frac{1}{N} \sum_{\substack{1\leq n\leq N\\ n\in E_{\delta, N}^{\ba}}} d(f^{a_{n}} x, f^{a_{n}} z)\\
&\leq \frac{1}{N} \sum_{1\leq n\leq N} d(f^{a_{n}} x, f^{a_{n}} z)\\
&\leq \frac{\delta^{2}}{2}<\delta^{2}.
\end{align*}
This implies that 
$$
\limsup_{\N\to \infty} \frac{\#(E_{\delta,N}^{\ba})}{N}<\delta. 
$$
Since 
\begin{align*}
\Big| S_{N}^{\ba} \phi (x)-S_{N}^{\ba}\phi (z) \Big| 
&\leq 
\frac{1}{N} \sum_{\substack{1\leq n\leq N\\ n\not\in E_{\delta,N}^{\ba}}} |\phi (f^{a_n} (x))-\phi (f^{a_{n}}(z))| \\
&+\frac{1}{N} \sum_{\substack{1\leq n\leq N\\ n\in E_{\delta,N}^{\ba}}} |\phi (f^{a_n} (x))-\phi (f^{a_{n}}(z))|\\
&\leq \frac{\epsilon}{2} +2 \|\phi\| \frac{\#(E_{\delta,N}^{\ba})}{N}.
\end{align*}
Thus, we have that
\begin{align*}
\limsup_{N\to \infty}\Big| S_{N}^{\ba} \phi (x)-S_{N}^{\ba}\phi (z) \Big|
&< \frac{\epsilon}{4} +2 \|\phi\| \limsup_{N\to \infty} \frac{\#(E_{\delta,N}^{\ba})}{N}\\
&\leq \frac{\epsilon}{4} +\frac{\epsilon}{4}=\frac{\epsilon}{2}.
\end{align*}

From Theorem~\ref{thm:uet1},
$$
\lim_{N\to \infty} S_{N}^{\ba} \phi (z)=L,
$$
we have an integer $N_{0}>1$ such that 
$$
\Big| S_{N}^{\ba}\phi (z) -L\Big| <\frac{\epsilon}{2}, 
\quad \forall\; N> N_{0}.
$$
Since 
$$
\Big| S_{N}^{\ba}\phi (x) -L \Big| \leq \Big| S_{N}^{\ba}\phi (x)- S_{N}^{\ba}\phi (z)\Big| +
\Big| S_{N}^{\ba}\phi (z) -L\Big|,
$$ 
we have that
\begin{align*}
\limsup_{N\to \infty} \Big| S_{N}^{\ba}\phi (x) -L \Big| 
&\leq \limsup_{N\to \infty} \Big| S_{N}^{\ba}\phi (x)- S_{N}^{\ba}\phi (z)\Big|\\
&+\limsup_{N\to \infty} \Big| S_{N}^{\ba}\phi (z) -L\Big|\\
&<\frac{\epsilon}{2} + \frac{\epsilon}{2}=\epsilon.
\end{align*}
Thus, 
$$
\lim_{N\to \infty} S_{N}^{\ba} \phi (x) =L
$$
This completes the proof. 
\end{proof}

\medskip 
\begin{corollary}~\label{cor:2}
With the same assumption as in Corollary~\ref{cor:uet2}, $f:Y\to Y$ is uniquely ergodic and thus minimal. 
\end{corollary}

\begin{proof}
Suppose $\nu\in \mathcal{EM}(f|Y)$ is another $f$-invariant ergodic probability measure.
Since $f|Y$ is an invertible $\ba$-MLS dynamical system and $\hbox{supp}(\nu)\subseteq Y$, $f|\hbox{supp}(\nu)$ is also an invertible $\ba$-MLS dynamical system.
Theorem~\ref{thm:uet1} implies that for any $\phi\in C(Y)$ and $x\in \hbox{supp}(\nu)$, 
$$
\lim_{N\to \infty} S_{N}^{\ba}\phi (x) =\int_{Y} \phi\; d\nu. 
$$  
This implies that 
$$
\int_{Y} \phi\; d\m =\int_{Y} \phi\; d\nu, \quad \forall \phi\in C(Y),
$$
which is equivalent to saying that $\nu=\mu$. Thus,  $f$ is uniquely ergodic. The unique ergodicity implies that $f: Y\to Y$ is minimal. 
\end{proof}

In~\cite{JL}, we have defined the following concepts, minimal $\ba$-MLS (abbreviated $\ba$-MMLS), minimal $\ba$-mean attractable (abbreviated $\ba$-MMA), miminally uniquely ergodic (abbreviated MUE). Let us recall them. 

We say $f$ is $\ba$-MMA if 
$$
X=\cup_{K} \hbox{\rm Basin}_{\ba} (K),
$$
where $K$ runs over all minimal subset of $f$ in $X$.
We say $f$ is $\ba$-MMLS if for every minimal subset $K$ of $f$ in $X$, $f: K\to K$ is an invertible $\ba$-MLS dynamical system.
We say $f$ is MUE if for every minimal subset $K$, $f: K\to K$ is uniquely ergodic. Now the result~\cite[Theorem 1]{JL} becomes a consequence of Theorem~\ref{thm:uet1}. 

\medskip
\begin{corollary}~\label{cor:3}
Suppose $f$ is $\ba$-MMLS, $\ba$-MMA, and $MUE$. Then for any $\phi\in C(X)$, 
$$
\lim_{N\to \infty} S_{N}^{\ba}\phi (x) =\int_{X} \phi\; d\m_{K}
$$
for any $x\in \hbox{\rm Basin}_{\ba}(K)$, where $\m_{K}$ is the unique ergodic measure for $f: K\to K$, and the convergence is uniform on $K$.
\end{corollary}

\section{\bf Uniformly Behaved Sequences in \texorpdfstring{$\N$}{N} with Arbitrary Density}~\label{sec:4}

We construct examples of uniformly behaved sequences in $\N$ with arbitrary density. 

Suppose $\ba=(a_n)_{n=1}^{\infty}$ is a subsequence of $\N$, that is, it is a strictly increasing sequence.  
Recall that the upper density and the lower density of $\ba$ in $\N$ is defined as
\[
\overline{D}(\ba)=\limsup_{N\to\infty}
\frac{\#\{n\mid 1\le a_n\le N\}}{N}
\]
and
\[
\underline{D}(\ba)=\liminf_{N\to\infty}
\frac{\#\{n\mid 1\le a_n\le N\}}{N}.
\]
If $\overline{D}(\ba)=\underline{D}(\ba)$, then this value is defined as the density of $\ba$ and denoted as $D(\ba)$. 

For each $m\ge1$, let
\[
I_m=[m^2,(m+1)^2).
\]
Then the length $|I_{m}|$ of $I_m$ is $2m+1$.

Fix $0<\rho<1$. Let
\[
L_m=\lfloor \rho(2m+1)\rfloor
\]
and define
\[
A_m=A_{m,\rho}=\{m^2+l\mid 0\le l\le L_m-1\}.
\]
Set
\[
A_{\rho}=\bigcup_{m=1}^{\infty} A_m.
\]
List $A_{\rho}$ as a strictly increasing sequence
\[
\ba_{\rho}=(a_n)_{n=1}^{\infty}.
\]

\begin{example}\label{exam:1}
The sequence $\ba_{\rho}$ is a uniformly behaved sequence in $\N$ with density $\rho$.
\end{example}

\begin{proof}
For any $N>0$, let $M$ be the natural number such that
\begin{equation}~\label{sw}
M^2+L_M\le N<(M+1)^2+L_{M+1}.
\end{equation}

We first prove that $D(\ba_{\rho})=\rho$. Observe that
\[
\sum_{m=1}^{M}L_m
\le
\#\{n\in\N \mid a_n\le N\}
\le
\sum_{m=1}^{M+1}L_m.
\]
Since
\[
\sum_{m=1}^{M+1}L_m
=
\sum_{m=1}^{M+1}\lfloor \rho(2m+1)\rfloor
\le
\sum_{m=1}^{M+1}\rho(2m+1),
\]
we obtain
\[
\sum_{m=1}^{M+1}L_m
\le
\rho(M+1)(M+2)+\rho(M+1).
\]
Hence
\[
\frac{\#\{n\in\N \mid a_n\le N\}}{N}
\le
\frac{\rho(M+1)(M+2)+\rho(M+1)}{M^2+L_M}.
\]

On the other hand,
\[
\sum_{m=1}^{M}L_m
=
\sum_{m=1}^{M}\lfloor \rho(2m+1)\rfloor
\ge
\sum_{m=1}^{M}(\rho(2m+1)-1).
\]
Therefore,
\[
\sum_{m=1}^{M}L_m
\ge
\rho M(M+2)-M.
\]
Thus,
\[
\frac{\#\{n\in\N \mid a_n\le N\}}{N}
\ge
\frac{\rho M(M+2)-M}{(M+1)^2+L_{M+1}}.
\]

Taking the limit as $N\to\infty$, we conclude that
\[
D(\ba_{\rho})=\rho
\]
since $L_M=O(M)$.

Next, we prove that $\ba_{\rho}$ is uniformly behaved in $\N$. 
For any $0<\theta<1$, consider 
\[
\frac{1}{N}\sum_{n=1}^{N}e^{2\pi i a_n\theta}.
\]

Since
\[
[(M+1)^2+L_{M+1}] - [M^2+L_M]
=2M+1+L_{M+1}-L_M,
\]
and $L_M=O(M)$, (\ref{sw}) implies that
\[
\lim_{N\to\infty}\frac{M^2+L_M}{N}=1.
\]
Moreover,
\[
\lim_{N\to\infty}
\frac{1}{N}
\sum_{n=M^2+L_M}^{N}e^{2\pi i a_n\theta}=0.
\]
Therefore, it suffices to prove that
\[
\lim_{M\to\infty}
\frac{1}{M^2+L_M}
\sum_{n=1}^{M^2+L_M}e^{2\pi i a_n\theta}=0.
\]
We prove this. 
Since 
\begin{align*}
\sum_{n=1}^{M^2+L_M}e^{2\pi i a_n\theta}
&=
\sum_{m=1}^{M}\sum_{l=0}^{L_m-1}e^{2\pi i(m^2+l)\theta}\\
&=
\sum_{m=1}^{M}e^{2\pi i m^2\theta}
\frac{1-e^{2\pi iL_m\theta}}{1-e^{2\pi i\theta}},
\end{align*}
\begin{align*}
\left|
\frac{1}{M^2+L_M}
\sum_{n=1}^{M^2+L_M}e^{2\pi i a_n\theta}
\right|
&\le
\frac{1}{M^2+L_M}
\sum_{m=1}^{M}
\left|
\frac{1-e^{2\pi iL_m\theta}}{1-e^{2\pi i\theta}}
\right|\\
&\le
\frac{2M}{M^2+L_M}
\frac{1}{|1-e^{2\pi i\theta}|}.
\end{align*}
Since $L_M=O(M)$, the right-hand side converges to $0$ as $M\to\infty$. 

Combining these two limits, we have that 
\begin{align*}
& \lim_{N\to \infty} \frac{1}{N}\sum_{n=1}^{N}e^{2\pi i a_n\theta} \\
= & \lim_{N\to \infty} \sum_{n=1}^{M^2+L_M}e^{2\pi i a_n\theta}+\lim_{N\to\infty}
\frac{1}{N}
\sum_{n=M^2+L_M}^{N}e^{2\pi i a_n\theta}\\
=& 0+0=0.
\end{align*}
Thus, $\ba_{\rho}$ is uniformly behaved in $\N$. We have completed the proof.
\end{proof}

Next, we construct a uniformly behaved sequence in $\N$ with density $0$.
Let
\[
L_m=\lfloor \sqrt{m}\rfloor
\]
and define
\[
A_m=A_{m,0}=\{m^2+l\mid 0\le l\le L_m-1\}.
\]
Set
\[
A_0=\bigcup_{m=1}^{\infty}A_m.
\]
List $A_0$ as a strictly increasing sequence $\ba_0=(a_n)_{n=1}^{\infty}$.

\begin{example}\label{exam:2}
The sequence $\ba_0$ is uniformly behaved in $\N$ with density $0$.
\end{example}

\begin{proof}
For any $N>0$, let $M$ be the natural number such that
\begin{equation}~\label{sw2}
M^2+L_M\le N<(M+1)^2+L_{M+1}.
\end{equation}  

We first prove that $D(\ba_0)=0$. Observe that
\[
\sum_{m=1}^{M}L_m
\le
\#\{n\in\N \mid a_n\le N\}
\le
\sum_{m=1}^{M+1}L_m
\]

Since
\[
\sum_{m=1}^{M+1}L_m
=
\sum_{m=1}^{M+1}\lfloor \sqrt{m}\rfloor
\le
\sum_{m=1}^{M+1}\sqrt{m},
\]
there exists a constant $C_0>0$ such that
\[
\sum_{m=1}^{M+1}L_m\le C_0 M^{3/2}.
\]
Hence,
\[
\frac{\#\{n\in\N \mid 1\leq a_n\le N\}}{N}
\le
\frac{C_0M^{3/2}}{M^2+L_M}.
\]
On the other hand, there exists a constant $C_1>0$ such that
\[
\sum_{m=1}^{M}L_m\ge C_1M^{3/2}.
\]
Thus,
\[
\frac{\#\{n\in\N \mid a_n\le N\}}{N}
\ge
\frac{C_1M^{3/2}}{(M+1)^2+L_{M+1}}.
\]
Taking the limit as $N\to\infty$, we conclude that
\[
D(\ba_0)=0
\]
since $L_M=O(\sqrt{M})$.

Now, we prove $\ba_{0}$ is uniformly behaved in $N$. For any $0<\theta<1$, consider
\[
\frac{1}{N}\sum_{n=1}^{N}e^{2\pi i a_n\theta}.
\]

Since
\[
[(M+1)^2+L_{M+1}] - [M^2+L_M]
=2M+1+L_{M+1}-L_M
\]
and $L_M=O(\sqrt{M})$, (\ref{sw2}) implies that 
\[
\lim_{N\to\infty}\frac{M^2+L_M}{N}=1
\]
Moreover,
\[
\lim_{N\to\infty}
\frac{1}{N}
\sum_{n=M^2+L_M}^{N}e^{2\pi i a_n\theta}=0.
\]
Therefore, it suffices to prove that
\[
\lim_{M\to\infty}
\frac{1}{M^2+L_M}
\sum_{n=1}^{M^2+L_M}e^{2\pi i a_n\theta}=0.
\]
Since 
\begin{align*}
\sum_{n=1}^{M^2+L_M}e^{2\pi i a_n\theta}
&=
\sum_{m=1}^{M}\sum_{l=0}^{L_m-1}e^{2\pi i(m^2+l)\theta}\\
&=
\sum_{m=1}^{M}e^{2\pi i m^2\theta}
\frac{1-e^{2\pi iL_m\theta}}{1-e^{2\pi i\theta}},
\end{align*}
\begin{align*}
\left|
\frac{1}{M^2+L_M}
\sum_{n=1}^{M^2+L_M}e^{2\pi i a_n\theta}
\right|
&\le
\frac{1}{M^2+L_M}
\sum_{m=1}^{M}
\left|
\frac{1-e^{2\pi iL_m\theta}}{1-e^{2\pi i\theta}}
\right|\\
&\le
\frac{2M}{M^2+L_M}
\frac{1}{|1-e^{2\pi i\theta}|}.
\end{align*}
Since $L_M=O(\sqrt{M})$, the right-hand side converges to $0$ as $M\to\infty$. 

Combining these two limits, we have that 
\begin{align*}
& \lim_{N\to \infty} \frac{1}{N}\sum_{n=1}^{N}e^{2\pi i a_n\theta} \\
= & \lim_{N\to \infty} \sum_{n=1}^{M^2+L_M}e^{2\pi i a_n\theta}+\lim_{N\to\infty}
\frac{1}{N}
\sum_{n=M^2+L_M}^{N}e^{2\pi i a_n\theta}\\
=& 0+0=0.
\end{align*}
Thus, $\ba_{0}$ is uniformly behaved in $\N$. We have completed the proof.
\end{proof}

The next example is constructed for Theorem~\ref{thm:ince}.
For $k\geq 1$, let
$$
b_k=8^k,
\qquad
\ell_k=3^k,
\qquad
I_k=\{b_k,b_k+1,\dots,b_k+\ell_k-1\}.
$$
Since
$$
b_k+\ell_k-1
=
8^k+3^k-1
<
2\cdot 8^k
<
8^{k+1}
=
b_{k+1},
$$
the blocks $I_k$ are pairwise disjoint and strictly ordered. Let 
$$
\widetilde{A} =\bigcup_{k=1}^{\infty} I_{k}.
$$
List elements in $\widetilde{A}$ as a strictly increasing sequence $\widetilde{\ba}=(a_n)_{n\in \N}$. 

\medskip
\begin{example}~\label{exam:3}
The sequence $\widetilde{\ba}$ is uniformly behaved in $\N$.
\end{example}

\begin{proof}
Let 
$$
L_K=\sum_{k=1}^{K}\ell_k
=
\sum_{k=1}^{K}3^k
=
\frac{3(3^K-1)}{2}.
$$

Fix $0<\theta <1$. If $N$ lies in the $(K+1)$-st block $I_{K+1}$, then the sum 
$$
\sum_{n=1}^{N}e^{2\pi i a_n\theta}=\sum_{k=1}^{K} \sum_{j=0}^{l_{k}-1} e^{2\pi i (b_{k}+j) \theta} +\sum_{j=0}^{S} e^{2\pi i (b_{K+1}+j) \theta}, 
$$
where $S\leq l_{K+1}-1$. 

For each geometric series for $1\leq k\leq K$, we have that 
$$
\Big| \sum_{j=0}^{l_{k}-1} e^{2\pi i (b_{k}+j)\theta}\Big| \leq \frac{2}{|1-e^{2\pi i\theta}|}.
$$
We also have that
$$
\Big| \sum_{j=0}^{S} e^{2\pi i (b_{K+1}+j)\theta}\Big| \leq \frac{2}{|1-e^{2\pi i\theta}|}.
$$
Thus 
$$
\Big| \sum_{n=1}^{N}e^{2\pi i a_n\theta}\Big| \leq \frac{2(K+1)}{|1-e^{2\pi i\theta}|}.
$$

Since $N\geq L_K$, we have
$$
\lim_{N\to \infty} \frac{2(K+1)}{N |1-e^{2\pi i \theta}|}=0.
$$
Thus, 
$$
\lim_{N\to\infty} \frac{1}{N}\sum_{n=1}^{N}e^{2\pi i a_{n}\theta}
=0.
$$
This says $\widetilde{\ba}$ is uniformly behaved in $\N$. 
\end{proof}

All examples we have constructed so far are subsequences of natural numbers; that is, they are strictly increasing sequences. Now we give some examples which are not subsequences.

Suppose $\ba=(a_{n})_{n\in\N}$ is a sequence taking values in $\N$ and ${\bf R}=( R_{k})_{k=1}^{\infty}$ is a subsequence of $\N$. Define $b_{n}=a_{k}$ for all $k\geq 1$ and all $R_{k}\leq n\leq R(k+1)-1$. Then ${\bf b}=(b_{n})_{n\in \N}$ is also a sequence taking values in $\N$. 

\medskip
\begin{proposition}
Suppose $\ba$ is a uniformly behaved sequence in $\N$ and there is a constant $C>0$ such that $R_{k}/k \leq C$ for all $k$. Then ${\bf b}$ is also a uniformly behaved sequence in $\N$.
\end{proposition}

The proof is not hard; we omit it.

From this proposition, we can get several examples that are not subsequences of $\N$.

\begin{example}
Suppose $0<\gamma\leq 1$. Then $\lfloor n^{\gamma}\rfloor$ is a uniformly behaved sequence in $\N$. 
\end{example}


Suppose $p$ is a fixed prime number. For a positive integer $m$, the notation $v_p(m)$
means largest non-negative integer $k$ such that $p^{k}\mid m$ but $p^{k+1}\nmid m$.  

\medskip
\begin{example}
Then $\ba=(a_{n}=1+v_{p}(n!))_{n=1}^{\infty}$ is a uniformly behaved sequence in $\N$. 
\end{example}

Given a prime number $p>1$, for any $n\in \N$, we use $v_{p}(n)$ to denote the number of times $p$ that $p$ appears in the prime factorization of $n$, that is, $p^{v_{p}(n)} |n$ and $p^{v_{p}(n) +1} \nmid n$. Recall that the prime Omega function and the prime omega function are defined as 
$$
\Omega(n)=\sum_{p|n} v_{p}(n)\quad \hbox{and}\quad \omega (n)=\sum_{p|n} 1.
$$
Furthermore, for a fixed prime number $q\geq1$ and a fixed integer $a\geq 1$, define
$$
\Omega_{q,a}(n)=\sum_{\substack{p|n\\p\equiv a\ (\mathrm{mod}\ q)}}\nu_p(n)\quad \hbox{and} \quad 
\omega_{q,a}(n)=\sum_{\substack{p\mid n\\p\equiv a\ (\mathrm{mod}\ q)}}1.
$$
When $q=1$ and $a=1$, $\Omega_{q,a}(n)$ and $\omega_{q,a}(n)$ recover $\Omega(n)$ and $\omega(n)$. 

\medskip
\begin{example}\label{exam:o}
For a fixed prime number $q\geq 1$ and a fixed integer $a\geq 1$ with $(a,q)=1$, both ${\bf \Omega}_{q, a}=(\Omega_{q,a}(n))_{n\in \N}$ and
${\bf \omega}_{q,a}=(\omega_{q,a}(n))_{n\in N}$ are uniformly behaved sequence in $\N$.
\end{example}

To prove this, we first review Hal\'asz criterion (see \cite[pp.~1191--1192]{GranvilleSoundararajan,Halasz1968,Halasz1971}). 

\medskip

\begin{theorem}[Qualitative Hal\'asz criterion]\label{thm:halasz}
Suppose $f:\N\to\mathbb C$ is a multiplicative function and satisfy $|f(n)|\leq1$.  If,
for every real $t$,
\begin{equation}\label{eq:halasz-distance}
  \sum_{p}\frac{1-\operatorname{Re}(f(p)p^{-it})}{p}=+\infty,
\end{equation}
where the sum is over all prime numbers, then
\[
  \frac{1}{N} \sum_{n=1}^{N} f(n)\longrightarrow 0 \hbox{ as } N\to \infty.
\]
\end{theorem}

We also need the following classical consequence of the prime number theorem. We use $p$ to denote a prime number. 

\medskip 
\begin{lemma}[Oscillatory reciprocal-prime sums]\label{lem:prime-oscillation}
Fix $t\in\mathbb R\setminus\{0\}$.  Then
\begin{equation}\label{eq:all-prime-osc}
  \sum_{p\leq x}\frac{p^{-it}}p=O_t(1).
\end{equation}
If $q\geq1$ is a fixed prime number and $a\geq 1$ is a fixed integer with $(a,q)=1$, then also
\begin{equation}\label{eq:ap-prime-osc}
  \sum_{\substack{p\leq x\\p\equiv a\ (\mathrm{mod}\ q)}}
       \frac{p^{-it}}p=O_{q,a, t}(1).
\end{equation}
Furthermore,
\begin{align}
  \sum_{p\leq x}\frac1p
    &=\log\log x+O(1),\label{eq:mertens-primes}\\
  \sum_{\substack{p\leq x\\p\equiv a\ (\mathrm{mod}\ q)}}\frac1p
    &=\frac1{\varphi(q)}\log\log x+O_{q,a}(1),
    \label{eq:mertens-ap}
\end{align}
where $\phi (\cdot)$ means Euler's Totient function.    
\end{lemma}

\begin{proof}
All four estimates follow by partial summation from the classical prime
number theorem error terms.  For fixed $q$ and $(a,q)=1$,
one has
\[
  \pi(x;q,a)=\frac{\operatorname{Li}(x)}{\varphi(q)}
       +O_{q,a}\!\left(xe^{-c_q\sqrt{\log x}}\right),
\]
and the case $q=1$ gives the corresponding formula for $\pi(x)$.  With
$t=0$, Stieltjes partial summation gives
\[
  \sum_{\substack{p\leq x\\p\equiv a\ (\mathrm{mod}\ q)}}\frac1p
  =\frac{\pi(x;q,a)}x+\int_2^x\frac{\pi(u;q,a)}{u^2}\,du
  =\frac1{\varphi(q)}\log\log x+O_q(1),
\]
because the error term is integrable after division by $u^2$; the case
$q=1$ is identical.  This proves \eqref{eq:mertens-primes} and
\eqref{eq:mertens-ap}.

For $t\neq0$, applying Stieltjes partial summation to $u^{-1-it}$ reduces
the main term in
\eqref{eq:ap-prime-osc} to a constant multiple of
\[
  \int_2^x\frac{u^{-1-it}}{\log u}\,du
  =\int_{\log2}^{\log x}\frac{e^{-itv}}v\,dv.
\]
This is bounded as $x\to\infty$ by Dirichlet's test.  The error term is
absolutely integrable after partial summation because
\[
  \int_2^\infty e^{-c_q\sqrt{\log u}}\frac{du}{u}<\infty.
\]
The required fixed-modulus prime number theorem and Mertens formulas are
standard consequences of the zero-free theory of $\zeta(s)$ and Dirichlet
$L$-functions; see, for example, Davenport
\cite{Davenport}.
\end{proof}

\begin{proof}[Proof of Example~\ref{exam:o}]
Let $A(n)$ denote either of the functions $\Omega_{q,a}(n)$ and $\omega_{q,a}(n)$. 
For $z=e^{2\pi i \theta}\neq1$, define 
$$
f_z(n)=z^{A(n)}: \N \to {\mathbb C}.
$$
In the prime omega case, $f_z(n)$ is multiplicative, and in the prime Omega case, $f_{z}(n)$ is completely multiplicative.  In either case
\[
  f_z(p)=
  \begin{cases}
    z,&p\equiv a\pmod q,\\
    1,&p\not\equiv a\pmod q.
  \end{cases}
\]
Primes dividing $q$ cause at most a finite change and may be ignored.

For $t=0$, \eqref{eq:mertens-ap} gives
\[
  \sum_{p\leq x}\frac{1-\operatorname{Re}f_z(p)}{p}
  =\frac{1-\operatorname{Re}z}{\varphi(q)}\log\log x+O_{q,a}(1)
  \longrightarrow+\infty.
\]
For $t\neq0$, let $P_{q,a}$ be the set of those primes congruent to $a$ modulo $q$,
then
\[
  \sum_{p\leq x}\frac{f_z(p)p^{-it}}p
  =\sum_{p\leq x}\frac{p^{-it}}p
   +(z-1)\sum_{\substack{p\leq x\\p\in P_{q,a}}}
                  \frac{p^{-it}}p+O_{q,a,t}(1)
  =O_{q,a,t}(1)
\]
by Lemma~\ref{lem:prime-oscillation}.  Consequently,
\[
  \sum_{p\leq x}\frac{1-\operatorname{Re}(f_z(p)p^{-it})}{p}
  =\log\log x+O_{q,a, t}(1)\longrightarrow+\infty.
\]
The qualitative Hal\'asz criterion now proves the assertion of Example~\ref{exam:o} for both 
${\bf \Omega}_{q,a}$ and ${\bf \omega}_{q,a}$. 
\end{proof}

\medskip
\begin{remark}
Taking $q=1$ and $a=1$, the above proof recovers the uniformly behaved property for both ${\bf \Omega}$ and ${\bf \omega}$. Thus the proof treats the classic prime Omega function and the 
prime omega function together, including the phase $\theta=1/2$.  This
avoids any need to extract a Selberg--Delange main term at the exceptional
point $z=-1$, where the factor $1/\Gamma(z)$ in the usual leading-term formula
vanishes.
\end{remark}

\medskip
\begin{remark}
The following sequences are not uniformly behaved in $\N$.
\begin{enumerate}
  \item Any bounded sequence with values in $\N$;
  \item $(n^{\gamma})_{n\in \N}$ for $\gamma >1$;
\item Euler's totient sequence $\varphi(n)$;
  \item The divisor-counting sequence $d(n)$;
  \item For fixed prime $p$, the valuation sequence $v_p(n)$.
\end{enumerate}
\end{remark}

\section{\bf i.i.d Bernoulli Models}~\label{sec:5}

Suppose $\alpha\in (0,1)$. Let $(\Omega, \mathcal{F}, \mathbb{P})$ be a probability space containing a sequence of independent and identically distributed random indicator variables $(\xi_m: \Omega \to \{0,1\})_{m=1}^\infty$ such that
$$
\mathbb{P}(\xi_m = 1) = \alpha \quad \text{and} \quad \mathbb{P}(\xi_m = 0) = 1 - \alpha.
$$
We define our random subset $A \subset \mathbb{N}$ such that $m \in A$ if and only if $\xi_m = 1$. Let $C(x) := \sum_{m=1}^x \xi_m$ denote the counting function of $A$. 

\medskip
\begin{lemma}\label{lem: almost sure density}
Almost surely, the set $A$ is infinite and the sequence $\ba=(a_n)_{n=1}^\infty$ formed by the elements in $A$ in strictly increasing order has asymptotic density $\alpha$ and $a_N\sim \frac{1}{\alpha}N$.
\end{lemma}

\begin{proof}
Since $\xi_m$ are i.i.d. with expectation $\mathbb{E}[\xi_m] = \alpha$, the strong law of large numbers guarantees that almost surely:
\begin{equation}
\lim_{x \to \infty} \frac{C(x)}{x} = \alpha.
\end{equation}
Because $\alpha > 0$, this implies $C(x) \to \infty$, so the set $A$ contains infinitely many elements almost surely, making the sequence $\ba =(a_n)_{n=1}^\infty$ well-defined.
Thus, the sequence formed by $A$ almost surely has density $\alpha$ (by substituting $x=N$), and since $C(a_N) = N$, we have almost surely $a_N \sim \frac{1}{\alpha} N$ (by substituting $x=a_N$).
\end{proof}


Define random variables
$$
Z_m(\theta) := (\xi_m - \alpha) e^{2\pi i m \theta}, \quad m\geq 1. 
$$
Notice that $\mathbb{E}[Z_m(\theta)] = 0$. Let
$$
f_x(\theta) = \frac{1}{x} \sum_{m=1}^x Z_m(\theta) = \frac{1}{x} \sum_{m=1}^x (\xi_m - \alpha) e^{2\pi i m \theta}
$$
be the normalized noise function. The following uniform decay of the noise is standard, but let us prove it.

\medskip
\begin{lemma}\label{lem:noise}
Almost surely, $\lim_{x \to \infty} \sup_{\theta \in [0, 1]} |f_x(\theta)| = 0$.
\end{lemma}

Before proving Lemma~\ref{lem:noise}, let us recall Hoeffding's concentration inequality.

\medskip
\begin{lemma}\label{lem:Hoeffding}
Let $X_1, ..., X_n$ be independent random variables such that $X_j\in [a_j,b_j]$ almost surely for all $1\le j\le n$. Let $S_n=\sum_{j=1}^n X_j$, then
\begin{align*}
\operatorname{P} \left(\left |S_n - \mathrm{E}\left [S_n \right] \right | \geq t \right) &\leq 2\exp \left(-\frac{2t^2}{\sum_{i=1}^n(b_i - a_i)^2} \right), \;\; \forall t>0.
\end{align*}
\end{lemma}

\begin{proof}[Proof of Lemma~\ref{lem:noise}]
For every fixed $0\leq \theta <1$,  
$$
Z_m(\theta)=(\xi_m - \alpha) \cos(2\pi m \theta) +i (\xi_m - \alpha) \sin (2\pi m \theta)=U_{m} +i V_{m}.
$$
Since $\xi_m \in \{0, 1\}$, $U_{m}, V_{m}\in [-\alpha, 1-\alpha]$.
Applying Lemma~\ref{lem:Hoeffding}, we have that 
$$
\mathbb{P}\left( \left| \sum_{m=1}^x U_m \right| \ge t \right) \le 2 \exp\left( - \frac{2t^2}{x \cdot 1^2} \right).
$$

For every $\epsilon>0$, let 
$$
t = x \frac{\epsilon}{\sqrt{2}},
$$
we have that 
$$
\mathbb{P}\left( \left| \frac{1}{x} \sum_{m=1}^x U_m \right| \ge \frac{\epsilon}{\sqrt{2}} \right) \le 2 \exp(- x \epsilon^2).
$$
Similarly, we have that 
$$
\mathbb{P}\left( \left| \frac{1}{x} \sum_{m=1}^x V_m \right| \ge \frac{\epsilon}{\sqrt{2}} \right) \le 2 \exp(- x \epsilon^2).
$$
Combining these two inequalities, we get
$$
\mathbb{P}\left( |f_x(\theta)| \ge \epsilon \right) \le 4 \exp(- x \epsilon^2).
$$

Next, we shall use an $\epsilon$-net and the Borel-Cantelli lemma to establish uniform decay of $f_x(\theta)$.

We first note that $f_x(\theta)$ is a Lipschitz-continuous function of $\theta$ with the Lipschitz constant $L_x = 2\pi x$. Indeed,
$$
|f_x'(\theta)| = \left|\frac{1}{x} \sum_{m=1}^x 2\pi i m (\xi_m - \alpha) e^{2\pi i m \theta} \right|\le 2\pi x.
$$

Secondly, we construct an evenly spaced grid of points ($\epsilon$-net) over the interval $[0, 1]$ with spacing $\eta = \frac{\epsilon}{2 L_x} = \frac{\epsilon}{4\pi x}$. The number $K_{x}$ of points in this grid satisfies that 
$$
K_x \le \frac{1}{\eta} + 1 \le \frac{5\pi x}{\epsilon}
$$
(for sufficiently large $x$). Let $\theta_k$, $ k=1,2,...,K_x$, denote the grid points. 
By the Lipschitz bound, for any $\theta\in [0,1]$, there exists $1\le k\le K_x$ such that 
$$
|f_x(\theta) - f_x(\theta_k)| \le K_x|\theta-\theta_k| \le L_x \eta = \epsilon/2.
$$
Thus, we get 
$$
\mathbb{P}\left( \sup_{\theta \in [0,1]} |f_x(\theta)| > \epsilon \right) 
\le \sum_{k=1}^{K_x}\mathbb{P}\left( |f_x(\theta_k)|> \frac{\epsilon}{2}\right)
$$
$$
\le K_x \cdot 4 \exp\left(- x \left(\frac{\epsilon}{2}\right)^2 \right)
\le \frac{20\pi x}{\epsilon} \exp\left( - \frac{x \epsilon^2}{4} \right).
$$
This implies that the series 
$$
\sum_{x=1}^\infty \mathbb{P}\left( \sup_{\theta \in [0,1]} |f_x(\theta)| > \epsilon \right)
$$
is a convergent series. The Borel-Cantelli Lemma says the event 
$$
\{ x\in \N\;|\; \sup_{\theta\in [0,1]} |f_x(\theta)| > \epsilon\}
$$ 
occurs only finitely many times almost surely. Since $\epsilon>0$ is an arbitrary number, we get that almost surely,
$$
\lim_{x \to \infty} \sup_{\theta \in [0, 1]} |f_x(\theta)| = 0.
$$
\end{proof}

From Lemma~\ref{lem:noise}, we have the following theorem. 

\medskip
\begin{theorem}~\label{thm:iid}
Suppose $(\xi_m: \Omega \to \{0,1\})_{m=1}^\infty$ is a sequence of identically distributed random variables with expectation $\mathbb{E}(\xi_{m})=\alpha$. Let $A \subset \mathbb{N}$ be the random set such that $m \in A$ if and only if $\xi_m = 1$. The random sequence $\ba=(a_n)_{n=1}^\infty$ lists
the elements in $A$ as a random strictly increasing subsequence in $\N$. Then, almost surely, the sequence $\ba=(a_n)_{n\in \N}$ is uniformly behaved in $\mathbb{N}$ with density $\alpha$. 
\end{theorem}

\begin{proof}
For any $0<\theta<1$, consider
$$
\frac{1}{N} \sum_{n=1}^N e^{2\pi i a_n \theta}=\frac{a_N}{N} \left( \frac{1}{a_N} \sum_{m=1}^{a_N} \xi_m e^{2\pi i m \theta} \right).
$$
Since $\xi_m = \alpha + (\xi_m - \alpha)$,
$$
\frac{1}{N} \sum_{n=1}^N e^{2\pi i a_n \theta} = \frac{a_N}{N} \left[ \alpha \left( \frac{1}{a_N} \sum_{m=1}^{a_N} e^{2\pi i m \theta} \right) + f_{a_N}(\theta) \right].
$$
Since 
$$
\lim_{N\to \infty} \frac{a_{N}}{N}=\frac{1}{\alpha}\quad \hbox{and}\quad 
\lim_{N\to \infty} \frac{1}{a_N} \sum_{m=1}^{a_N} e^{2\pi i m \theta} =0
$$
and since 
Lemma~\ref{lem:noise},
almost surely, 
\begin{align*}
& \lim_{N\to \infty} \frac{1}{N} \sum_{n=1}^N e^{2\pi i a_n \theta}\\
= & \Big(\lim_{N\to \infty} \frac{a_N}{N}\Big) \left[ \alpha \lim_{N\to \infty} \left( \frac{1}{a_N} \sum_{m=1}^{a_N} e^{2\pi i m \theta} \right) + \lim_{N\to \infty} f_{a_N}(\theta) \right]\\
=& \frac{1}{\alpha} \left[\alpha \cdot 0 + 0\right] =0.
\end{align*}
Thus, almost surely, the random sequence $\ba$ is uniformly behaved in $\N$.  
We have completed the proof.
\end{proof}

In the proof of Theorem~\ref{thm:iid}, $\alpha >0$ is essential. Next, we construct a random uniformly behaved sequence in $\N$ whose density is $0$.  

Let $(X_n)_{n=1}^\infty$ be a sequence of independent random variables such that $X_n$ is uniformly distributed over the discrete set $\{0, 1, 2, \dots, n\}$. Define 
\begin{equation}~\label{rs}
a_n = n^3 + X_n.
\end{equation}
It is easy to see $\ba=(a_n)_{n\in \N}$ has zero density for any realization of $X_n$ and that the gap between consecutive elements $a_n - a_{n-1} \to \infty$ as $n\to \infty$.

\medskip
\begin{theorem} \label{thm:ub_prob}
Almost surely, the random sequence $\ba$ in (\ref{rs}) is uniformly behaved in $\mathbb{N}$ with density $0$. 
\end{theorem}

\begin{proof}
For any $0<\theta <1$, consider
$$
\frac{1}{N} \sum_{n=1}^N e^{2\pi i a_n \theta}.
$$

Let 
$$
Y_n(\theta) = e^{2\pi i a_n \theta} = e^{2\pi i n^3 \theta} e^{2\pi i X_n \theta}.
$$
Since $X_n$ is uniformly distributed on $\{0, \dots, n\}$, the expectation
$$
\mathbb{E}[Y_n(\theta)] = e^{2\pi i n^3 \theta} \frac{1}{n+1} \sum_{k=0}^n e^{2\pi i k \theta} = e^{2\pi i n^3 \theta} \frac{1}{n+1} \frac{1 - e^{2\pi i (n+1)\theta}}{1 - e^{2\pi i \theta}}.
$$
For any fixed $0<\delta<1/2$, since 
$$
|1 - e^{2\pi i \theta}| = 2\sin(\pi \theta) \ge 2\sin(\pi \delta), \quad \forall\; \theta \in [\delta, 1-\delta].
$$
$$
|\mathbb{E}[Y_n(\theta)]| \le \frac{1}{(n+1) \sin(\pi \delta)}.
$$

Let 
$$
M_\delta = \frac{1}{\sin(\pi \delta)}.
$$
Then the expectation 
$$
\left|\mathbb{E}\Big[\frac{1}{N} \sum_{n=1}^N e^{2\pi i a_n \theta}\Big]\right| \le \frac{1}{N} \sum_{n=1}^N \frac{M_\delta}{n+1} \le M_\delta \frac{\log(N+1)}{N}.
$$
Hence,
$$
\lim_{N\to\infty} \mathbb{E}\Big[\frac{1}{N} \sum_{n=1}^N e^{2\pi i a_n \theta}\Big] =0, \quad \hbox{uniform on $[\delta, 1-\delta]$}.
$$

Let 
$$
Z_n(\theta) = Y_n(\theta) - \mathbb{E}[Y_n(\theta)].
$$
The random variables $Z_n$ are independent and bounded. Indeed,  the real and imaginary parts of $Y_n$ are in $[-1, 1]$. 
Applying Lemma~\ref{lem:Hoeffding}, for any $\epsilon > 0$:
$$
\mathbb{P} \left( \left| \frac{1}{N} \sum_{n=1}^N \text{Re}(Z_n) \right| > \frac{\epsilon}{\sqrt{2}} \right) \le 2 \exp\left(-\frac{N \epsilon^2}{4}\right)
$$
and 
$$
\mathbb{P} \left( \left| \frac{1}{N} \sum_{n=1}^N \text{Im}(Z_n) \right| > \frac{\epsilon}{\sqrt{2}} \right) \le 2 \exp\left(-\frac{N \epsilon^2}{4}\right).
$$
Thus, we get that, for 
$$
F_N(\theta) = \frac{1}{N} \sum_{n=1}^N e^{2\pi i a_n \theta} -\mathbb{E}\Big[\frac{1}{N} \sum_{n=1}^N e^{2\pi i a_n \theta}\Big]=\frac{1}{N}\sum_{n=1}^{N} Y_{n}(\theta) -\mathbb{E}\Big[\frac{1}{N}\sum_{n=1}^{N} Y_{n}(\theta)\Big],
$$
$$
\mathbb{P} \left( \left| F_{N}(\theta)\right| > \epsilon \right) \le 4 \exp\left(-\frac{N \epsilon^2}{4}\right).
$$

\medskip
\begin{lemma}\label{lem:lipschitz}
The random variable $F_{N}(\theta)$ is a Lipschitz function of $\theta$ with the Lipschitz constant $L_{N}=8\pi N^{3}$. More precisely, 
for any $\theta_1, \theta_2 \in \mathbb{R}$, 
$$
|F_N(\theta_1) - F_N(\theta_2)| \le 8\pi N^3 |\theta_1 - \theta_2|.
$$
\end{lemma}

\begin{proof}
The derivative with respect to $\theta$
$$
\Big( \frac{1}{N} \sum_{n=1}^N e^{2\pi i a_n \theta}\Big)'  = \frac{1}{N} \sum_{n=1}^N 2\pi i (n^3 + X_n) e^{2\pi i (n^3 + X_n)\theta}.
$$
Since $X_{n} \leq N$ for for all $1\leq n\leq N$, 
\begin{align*}
\left|\Big( \frac{1}{N} \sum_{n=1}^N e^{2\pi i a_n \theta}\Big)' \right| &
\le  \frac{1}{N} \sum_{n=1}^N 2\pi (n^3 + X_n) \left| e^{2\pi i (n^3 + X_n)\theta} \right|\\
\le & \frac{1}{N} \sum_{n=1}^N 2\pi (2N^3) = 4\pi N^3.
\end{align*}

Since $X_n$ is uniformly distributed over the discrete set $\{0, 1, \dots, n\}$, we have:
$$
\mathbb{E}\Big[\frac{1}{N} \sum_{n=1}^N e^{2\pi i a_n \theta}\Big] = \frac{1}{N} \sum_{n=1}^N \frac{1}{n+1} \sum_{k=0}^n e^{2\pi i (n^3 + k)\theta}.
$$
The derivative with respect to $\theta$
$$
\Big(\mathbb{E}\Big[\frac{1}{N} \sum_{n=1}^N e^{2\pi i a_n \theta}\Big]\Big)' = \frac{1}{N} \sum_{n=1}^N \frac{1}{n+1} \sum_{k=0}^n 2\pi i (n^3 + k) e^{2\pi i (n^3 + k)\theta}. 
$$
Hence:
$$
\left| \Big(\mathbb{E}\Big[\frac{1}{N} \sum_{n=1}^N e^{2\pi i a_n \theta}\Big]\Big)'  \right| \le \frac{1}{N} \sum_{n=1}^N \frac{1}{n+1} \sum_{k=0}^n 2\pi (n^3 + k).
$$
Since $k \le n \le N$, we have that 
$$
\left| \Big(\mathbb{E}\Big[\frac{1}{N} \sum_{n=1}^N e^{2\pi i a_n \theta}\Big]\Big)'  \right| \le \frac{1}{N} \sum_{n=1}^N \frac{1}{n+1} \sum_{k=0}^n 4\pi N^3 = \frac{1}{N} \sum_{n=1}^N 4\pi N^3 = 4\pi N^3.
$$

The estimates of two derivatives with respect to $\theta$ give us that 
\begin{align*}
|F_N'(\theta)| & = \left| \Big( \frac{1}{N} \sum_{n=1}^N e^{2\pi i a_n \theta}\Big)' -\Big(\mathbb{E}\Big[\frac{1}{N} \sum_{n=1}^N e^{2\pi i a_n \theta}\Big]\Big)' \right|\\
& \le \left| \Big( \frac{1}{N} \sum_{n=1}^N e^{2\pi i a_n \theta}\Big)'\right| +\left| \Big(\mathbb{E}\Big[\frac{1}{N} \sum_{n=1}^N e^{2\pi i a_n \theta}\Big]\Big)' \right|\\
& \le  4\pi N^3 + 4\pi N^3 = 8\pi N^3.
\end{align*}
Therefore:
$$
|F_N(\theta_1) - F_N(\theta_2)| \le 8\pi N^3 |\theta_1 - \theta_2|, \quad \forall\; \theta_{1}, \theta_{2}\in \mathbb{R}.
$$
\end{proof}

We pick from the interval $I_\delta=[\delta, 1-\delta]$ with an $\eta$-net of evenly spaced points with distance $\eta = \frac{\epsilon}{2 L_N}$. The number of points in this net is 
$$
K_N \le \frac{1}{\eta} + 1 \le \frac{17\pi N^3}{\epsilon}.
$$
Similar to the proof in Lemma~\ref{lem:noise},
$$
\mathbb{P} \left( \sup_{\theta \in I_\delta} \left| F_{N}(\theta) \right| > \epsilon \right) \le \frac{17\pi N^3}{\epsilon} \cdot 4 \exp\left(-\frac{N \epsilon^2}{16}\right).
$$
This implies that the series
$$
\sum_{N=1}^{\infty} \mathbb{P} \left( \sup_{\theta \in I_\delta} \left| F_{N}(\theta) \right| > \epsilon \right)
$$ 
is a convergent series. The Borel-Cantelli Lemma implies that  the event 
$$
\sup_{\theta \in I_\delta} \left| F_{N}(\theta) \right| > \epsilon
$$
occurs only for finitely many $N$ almost surely. Since $\epsilon >0$ is arbitrary, we get almost surely,
$$
\lim_{N\to \infty} \sup_{\theta \in I_\delta} \left| F_{N}(\theta)\right|=\lim_{N \to \infty} \sup_{\theta \in I_\delta} \left|  \frac{1}{N} \sum_{n=1}^N e^{2\pi i a_n \theta} - \mathbb{E}\Big[ \frac{1}{N} \sum_{n=1}^N e^{2\pi i a_n \theta}\Big] \right|=0. 
$$

Since 
$$
\lim_{N\to \infty} \mathbb{E}\Big[\frac{1}{N} \sum_{n=1}^N e^{2\pi i a_n \theta}\Big] =0, \quad \hbox{uniform on $I_{\delta}$},
$$
we have that almost surely, 
$$
\lim_{N \to \infty} \sup_{\theta \in I_\delta}  \Big\{\frac{1}{N} \sum_{n=1}^N e^{2\pi i a_n \theta} \Big\}=0. 
$$
Finally, since 
$$
(0,1) =\cup_{k=3}^{\infty}[\delta_{k}, 1-\delta_{k}]
$$
for $\delta_{k}=1/k$, we get that almost surely,
$$
\lim_{N \to \infty} \sup_{\theta \in (0,1)} \Big\{\frac{1}{N} \sum_{n=1}^N e^{2\pi i a_n \theta} \Big\} =0.
$$ 
This says that almost surely, $\ba$ is uniformly behaved in $\N$.
\end{proof}

\section{\bf Sum of Digits}~\label{sec:6}

Let $q\geq 2$ be an integer. Consider the base $q$ expansion of a natural number $n$,
$$
n= d_{0}+d_{1} q +\cdots + d_{i-1} q^{i-1}, \quad 0\leq d_{j}<q, \;\; 0\leq j\leq i-1.
$$
Define 
$$
s_{q} (n)=d_{0}+d_{1}+\cdots +d_{i-1}.
$$
 The following table illustrates the case when $q=2$, $q=3$, and $q=10$:
\begin{table}[h]
\footnotesize
\centering
\renewcommand{\arraystretch}{1.5}
\begin{tabular}{|l|c|c|c|c|c|c|c|c|c|c|}
\hline
\textbf{$n$} & \textbf{1} & \textbf{2} & \textbf{3} & \textbf{4} & \textbf{5} & \textbf{6} & \textbf{7} & \textbf{8} & \textbf{9} & \textbf{10} \\ \hline
\textbf{Base 2} & $1$ & $1$ & $2$ & $1$ & $2$ & $2$ & $3$ & $1$ & $2$ & $2$ \\ \hline
\textbf{Base 3} & $1$ & $2$ & $1$ & $2$ & $3$ & $2$ & $3$ & $4$ & $1$ & $2$ \\ \hline
\textbf{base 10} & 1 & 2 & 3 & 4 & 5 & 6 & 7 & 8 & 9 & 1 \\ \hline
\end{tabular}
\end{table}\\
We see that ${\bf s}_{q}= ( s_{q}(n))_{n\in \N}$ is a sequence taking values in $\N$. It is not a subsequence of $ \N$. But we have the following result.

\medskip
\begin{theorem}~\label{thm:sdub}
The sequence ${\bf s}_{q}$ is a uniformly behaved sequence in $\N$.
\end{theorem}

Before proving this theorem, we prove a lemma first.
Suppose 
$$
A(n): \N \to \Z
$$ 
is a map and $\eta_{j}\in [0,1]$ is a sequence of numbers such that $\eta_{j}\to 0$ as $j\to \infty$. Consider blocks of length $q^{j}$,
$$
I_{i,j} =[iq^{j}, (i+1)q^{j}],
$$
where $i\geq 0$ is an integer. 

\medskip
\begin{lemma}~\label{sdlem}
Suppose $\theta\in [0,1)$ is a real number. If for every block $I_{i,j}$, we have
$$
\Big|\sum_{n\in I_{i,j}} e^{2\pi i \theta A(n)}\Big|\leq q^{j}\eta_{j},
$$
then 
$$
\lim_{N\to \infty} \frac{1}{N} \sum_{n=0}^{N-1} e^{2\pi i \theta A(n)} =0.
$$
\end{lemma}

\begin{proof}
Suppose $k\geq 0$ be the unique integer such that $q^{k}\leq N< q^{k+1}$. Then
$$
N=d_{0} +d_{1} q+\cdots+ d_{k} q^{k}, \quad \quad 0\leq d_{j}<q, \;\; 0\leq j\leq k.
$$
Then we can write the following sum as several sums,
$$
\sum_{n=0}^{N-1} e^{2\pi i \theta A(n)} 
= \sum_{j=0}^{k} \sum_{i=0}^{d_{j}-1} \sum_{I_{B_{i,j}}} e^{2\pi i \theta A(n)}.
$$
This implies that 
$$
\Big|\sum_{n=0}^{N-1} e^{2\pi i \theta A(n)}\Big|
\leq \sum_{j=0}^{k} \sum_{i=0}^{d_{j}-1} \Big|\sum_{I_{B_{i,j}}} e^{2\pi i \theta A(n)}\Big|
\leq (q-1) \sum_{j=0}^{k} q^{j} \eta_{j}.
$$
Thus
$$
\Big| \frac{1}{N} \sum_{n=0}^{N-1} e^{2\pi i \theta A(n)} \Big| \leq (q-1)\sum_{j=0}^{k} \frac{q^{j}}{q_{k}} \eta_{j}\to 0, \quad N\to \infty.
$$
We proved the lemma. 
\end{proof}

\begin{proof}[Proof of Theorem~\ref{thm:sdub}]
For any $0<\theta<1$, let $z=e^{2\pi i \theta} \not =1$.
Then one can check
$$
a=\frac{|1+z+z^{2}+\cdots+z^{q-1}|}{q} <1.
$$
Let $\eta_{j}=a^{j}$. Then $\eta_{j} \to 0$ as $j\to \infty$. 

Consider 
$$
\sum_{n=0}^{N} e^{2\pi i \theta s_{q} (n)}=\sum_{n=0}^{N} z^{s_{q}(n)}.
$$
Fix $j\geq 0$, any $0\leq n<q^{j}$, we have 
$$
n=d_{0}+d_{1}q +\cdots +d_{j-1}q^{j-1},
$$
where $d_{0}$, $d_{1}$, $\cdots$, $d_{j-1}$ run from $0$ to $q-1$. Thus, we have that 
$$
\sum_{n=0}^{q^{j}-1} z^{s_{q}(n)} =\sum_{d_{0}=0}^{q-1}\sum_{d_{1}=0}^{q-1}\cdots \sum_{d_{j-1}=0}^{q-1} z^{d_{0}+d_{1}+\cdots +d_{j-1}} =\prod_{i=0}^{j-1} \Big(\sum_{d=0}^{q-1} z^{d}\Big)
$$
$$
=(1+z+\cdots+z^{q-1})^{j}.
$$
This implies that 
$$
\Big| \frac{1}{q^{j}} \sum_{n=0}^{q^{j}-1} z^{s_{q}(n)}\Big| =\Big( \frac{|1+z+\cdots+z^{q-1}|}{q}\Big)^{j} =\eta_{j}\to 0\quad \hbox{as $j\to \infty$}.
$$

Consider blocks $I_{i, j} =[i q^{j}, (i+1)q^{j}]$ for $0\leq i<q-1$ and $j\geq 0$.  For any $m\in I_{i,j}$, $m=iq^{j} +n$, $0\leq n<q^{j}$,
$$
s_{q}(m) =s_{q} (iq^{j}) +s_{q}(n) =i+s_{q}(n).
$$
Then
$$
\frac{1}{q^{j}}\sum_{m\in I_{i,j}}z^{s_{q}(m)}
=\frac{1}{q^{j}}\sum_{m=iq^{j}}^{(i+1)q^{j}-1} z^{s_{q}(m)}
=\frac{1}{q^{j}}\sum_{n=0}^{q^{j}-1} z^{i+s_{q}(n)}
$$
$$
=z^{i} \frac{1}{q^{j}}\sum_{n=0}^{q^{j}-1}z^{s_{q}(n)}=z^{i} \Big(\frac{1+z+\cdots+z^{q-1}}{q}\Big)^{j}.
$$
Therefore, 
$$
\Big|\sum_{m\in I_{i,j}}z^{s_{q}(m)}\Big|\leq q^{j} \eta_{j}.
$$
This is the condition in Lemma~\ref{sdlem}. Now Lemma~\ref{sdlem} implies that
$$
\lim_{N\to \infty}\frac{1}{N} \sum_{n=1}^{N} e^{2\pi i\theta s_{q}(n)}=0.
$$
We have proved that $\{s_{q}(n)\}_{n\in \N}$ is a uniformly behaved sequence in $\N$.
\end{proof}

\section{\bf Sum of Digits modulo \texorpdfstring{$S$}{S}}~\label{sec:7}

The sequence of sums of digits from the last section is not a subsequence of $\N$. In this section, we modify the construction to obtain a subsequence of $\N$ from the sum of digits, which again is a uniformly behaved sequence in $\N$. However, the proof needs more work. 

Let $q \ge 2$ be an integer. For $1\le p \le q-1$, let $S \subset \{0, 1, \dots, q-1\}$ be a fixed subset of size $p$. Let $s_q(m)$ denote the sum of the digits of $m$ in base $q$. We define a set $A_{p,q} \subset \mathbb{N}$ as:
$$
A_{p,q} = \{ m \in \mathbb{N} : s_q(m) \pmod q \in S \}.
$$
We define our sequence ${\bf s}_{q,p}= (a_n)_{n=1}^\infty$ to be the elements of $A_{p,q}$ enumerated in strictly increasing order.
The following table illustrates the case when $q=3$, $p=1$, and $S=\{0\}$:
\begin{table}[h]
\footnotesize
\centering
\renewcommand{\arraystretch}{1.5}
\begin{tabular}{|l|c|c|c|c|c|c|c|c|c|c|}
\hline
\textbf{$m$} & \textbf{1} & \textbf{2} & \textbf{3} & \textbf{4} & \textbf{5} & \textbf{6} & \textbf{7} & \textbf{8} & \textbf{9} & \textbf{10} \\ \hline
\textbf{Base 3} & $1_3$ & $2_3$ & $10_3$ & $11_3$ & $12_3$ & $20_3$ & $21_3$ & $22_3$ & $100_3$ & $101_3$ \\ \hline
\textbf{$s_3(m) \pmod 3$} & 1 & 2 & 1 & 2 & 0 & 2 & 0 & 1 & 1 & 2 \\ \hline
\textbf{In $A_{1,3}$?} & No & No & No & No & Yes & No & Yes & No & No & No \\ \hline
\end{tabular}
\end{table}

\medskip
\begin{theorem}~\label{thm:sd}
The sequence ${\bf s}_{q,p}$ constructed above is uniformly behaved in $\mathbb{N}$ and has asymptotic density $p/q$.
\end{theorem}

\begin{proof}
The proof relies on the following lemmas:

\medskip
\begin{lemma}\label{lem:average lemma}
For any $\theta \in \mathbb{R}$ and $\beta = j/q$ ($1 \le j \le q-1$), let 
$$
E(x) = \sum_{m=0}^{x-1} e^{2\pi i (\beta s_q(m) + m \theta)}.
$$
Then 
$$
\lim_{x \to \infty} \frac{1}{x} E(x) = 0.
$$
\end{lemma}

\medskip
\begin{lemma}\label{decomposition lemma}
Let $\chi(\cdot)$ be the indicator function for the set $A_{p,q}$. For $m\in \mathbb N$,
$$
    \chi(m) = \sum_{c \in S} \frac{1}{q} \sum_{j=0}^{q-1} e^{2\pi i j \frac{s_q(m) - c}{q}}.
$$
\end{lemma}

\medskip
\begin{lemma}\label{calculus lemma}
    Let 
    $$
    |\phi(x)| = \left| \frac{\sin(\pi q x)}{q \sin(\pi x)} \right|.
    $$
    Then there exists a constant $c_q>0$ only depending on $q$ such that 
    $$
    |\phi(x)|\le 1-c_q\|x\|^2.
    $$
\end{lemma}

By Lemma \ref{decomposition lemma}, we have:
\begin{equation}\label{exponential sum decomposition}
\chi(m) = \sum_{c \in S} \frac{1}{q} \sum_{j=0}^{q-1} e^{2\pi i j \frac{s_q(m) - c}{q}} = \sum_{j=0}^{q-1} w_j e^{2\pi i \frac{j}{q} s_q(m)},
\end{equation}
where 
$$
w_j = \frac{1}{q} \sum_{c \in S} e^{-2\pi i \frac{j c}{q}}.
$$
Notice that 
$$
w_0 = \frac{|S|}{q} = \frac{p}{q}.
$$

First, we determine the density of this sequence. To this end, we evaluate the average of $\chi(m)$:
$$
\frac{1}{x} \sum_{m=1}^x \chi(m) = w_0 + \sum_{j=1}^{q-1} w_j \left( \frac{1}{x} \sum_{m=1}^x e^{2\pi i \frac{j}{q} s_q(m)} \right).
$$
Note that for the summation in the parenthesis, shifting the summation bounds from $\sum_{m=0}^{x-1}$ to $\sum_{m=1}^{x}$ alters at most 2 terms (each of which has absolute value $1$), contributing $O(1/x) \to 0$. By Lemma \ref{lem:average lemma} (setting $\theta = 0$ and $\beta = j/q$), the sum inside the parenthesis tends to $0$ as $x \to \infty$.
Thus, 
$$
\lim_{x \to \infty} \frac{1}{x} \sum_{m=1}^x \chi(m) = \frac{p}{q}.
$$
This means that the number of elements of $A_{p,q}$ up to $x$ is asymptotically $\frac{p}{q} x$. 
Since $a_n$ is the $n$-th element of $A_{p,q}$, we have $n \sim \frac{p}{q} a_n$, which gives $a_n \sim \frac{q}{p} n$. The sequence indeed has asymptotic density $p/q$.

\vspace{3mm}
Next, we prove that $(a_n)$ is uniformly behaved. Let $\theta \in (0, 1)$. We investigate the sum:
$$
\frac{1}{x} \sum_{m=1}^x \chi(m) e^{2\pi i m \theta} = w_0 \left( \frac{1}{x} \sum_{m=1}^x e^{2\pi i m \theta} \right) + \sum_{j=1}^{q-1} w_j \left( \frac{1}{x} \sum_{m=1}^x e^{2\pi i \left(\frac{j}{q} s_q(m) + m \theta \right)} \right).
$$
For the first term, since $0 < \theta < 1$, we know $e^{2\pi i \theta} \neq 1$. Threrefore, the sum of the geometric progression $\sum_{m=1}^x e^{2\pi i m \theta}$ is uniformly bounded by $2/(|1 - e^{2\pi i \theta}|)$. Dividing by $x$, we see the first term tends to $0$ for any fixed choice of $\theta$.
For the remaining terms ($1 \le j \le q-1$), Lemma \ref{lem:average lemma} applies directly with $\beta = j/q$, showing that the second term also tends to $0$.
Thus, 
$$
\lim_{x \to \infty} \frac{1}{x} \sum_{m=1}^x \chi(m) e^{2\pi i m \theta} = 0.
$$

Finally, we connect this indicator function average to the sequence average:
$$
\frac{1}{N} \sum_{n=1}^N e^{2\pi i a_n \theta} = \frac{1}{N} \sum_{m=1}^{a_N} \chi(m) e^{2\pi i m \theta} = \frac{a_N}{N} \left( \frac{1}{a_N} \sum_{m=1}^{a_N} \chi(m) e^{2\pi i m \theta} \right).
$$
Because $\lim_{N \to \infty} \frac{a_N}{N} = \frac{q}{p}$ and the term inside the parentheses tends to $0$, we conclude:
$$
\lim_{N \to \infty} \frac{1}{N} \sum_{n=1}^N e^{2\pi i a_n \theta} = \frac{q}{p} \cdot 0 = 0.
$$
This concludes the proof that $(a_n)$ is uniformly behaved in $\mathbb{N}$ and has density $p/q$.
\end{proof}

We now extend the above construction to find a uniformly behaved sequence of any density in $\alpha\in (0,1)$.
We choose a sequence of rational numbers $\alpha_k = p_k/q_k$ such that $\lim_{k\to\infty} \alpha_k = \alpha$. 
Let $\chi_k(m)$ be the indicator function of the uniformly behaved sequence of density $\alpha_k$ constructed in Theorem~\ref{thm:sd}, namely the sequence formed by elements in $A_k:=A_{p_k,q_k}$ enumerated in strictly increasing order, and let 
$$
C_k(x) = \sum_{m=1}^x \chi_k(m)
$$ 
be its counting function. We recall that from  \eqref{exponential sum decomposition} that for any $k\ge 1$ and rational density $\alpha_k = p_k/q_k$, the indicator function $\chi_k(m)$ of the sequence $A_k$ can be written as
$$
    \chi_k(m) = \alpha_k + D_k(m)
$$
where $D_k(m)$ 
$$
D_k(m) = \sum_{j=1}^{q_k-1} w_{k, j} e^{2\pi i \frac{j}{q_k} s_{q_k}(m)} 
$$
with $w_{k, j}:=\frac{1}{q_k} \sum_{c \in S_k} e^{-2\pi i \frac{j c}{q_k}}$ (recall $S_k$ is any fixed subset of $\{1,2,...,q_k\}$ of cardinality $p_k$ and $s_{q_k}(m)$ is the sum of digits of $m$ in base $q_k$).

To construct our sequence, we need the following lemma on the
uniform decay of the exponential sums of digits components:

\begin{lemma}\label{uniform digits lemma}
For the sequence component $D_k(m)$, define the maximum error over all real $\theta$:
$$
U_k(y) = \sup_{\theta \in \mathbb{R}} \left| \frac{1}{y} \sum_{m=1}^y D_k(m) e^{2\pi i m \theta} \right|. 
$$
Then $\lim_{y \to \infty} U_k(y) = 0$.
\end{lemma}

By the definition of asymptotic density, for each $k\ge 1$, there exists $M_k>0$ such that for all $x \ge M_k$, 
$$
\left| \frac{C_k(x)}{x} - \alpha_k \right| \le \frac{1}{k}.
$$

 Consider an increasing sequence of integers $(N_k)_{k=1}^\infty$ constructed recursively as follows. Let Let $N_0=1$ and $N_1 = 2$. For $k \ge 1$, in view of Lemma \ref{uniform digits lemma}, we choose $N_{k+1}$ to be any integer satisfying:
\begin{enumerate}
\item   $ N_{k+1} \ge \max(2M_{k+1}, \, (k+1) N_k)$, and
\item  For all $y \ge N_{k+1}-1$, the uniform error $U_k(y) \le \frac{1}{k+1}$.
\end{enumerate}

Consider the partition of $\mathbb N=\cup_{k=0}^{\infty} I_k$ where $I_k=[N_k, N_{k+1}-1]$. We define the set $A$ by its indicator function $\chi_A(\cdot)$ as follows: For $m\in \mathbb N$, if $m\in I_k$, then we set $\chi_A(m):=\chi_k(m)$. In other words, $A=\cup_{k=0}^{\infty} (I_k\cap A_k)$. As before, the sequence ${\bf s}_{q, \alpha}=(a_n)_{n=1}^{\infty}$ is elements in $A$ enumerated in strictly increasing order. As a consequence of Theorem~\ref{thm:sd}, we have that

\medskip
\begin{corollary}~\label{cor:sd}
The sequence ${\bf s}_{q, \alpha}$ is a uniformly behaved sequence in $\N$ with density $\alpha$.
\end{corollary}

\begin{proof}
We need the following error identity on intervals to show that the density of ${\bf s}_{q,\alpha}$ equals $\alpha$. We state it as a lemma. 

\medskip
\begin{lemma}\label{lem:concat}
Let $A$ and $B$ be subsets of $\mathbb{N}$ with counting functions 
$$
C_A(x):=\sum_{m=1}^x \chi_A(m)\quad \hbox{and}\quad  C_B(x):=\sum_{m=1}^x \chi_B(m).
$$
Suppose that $A$ and $B$ are identical on the interval $[L, R]$, meaning 
$$
A \cap [L, R] = B \cap[L, R].
$$
Let $\alpha \in \mathbb{R}$ be any fixed number (the ``target density"). Define the error functions:
\begin{equation}\label{err functions} \operatorname{err}_A(y) = \frac{C_A(y)}{y} - \alpha \quad \text{and} \quad \operatorname{err}_B(y) = \frac{C_B(y)}{y} - \alpha. \end{equation}
Then for any integer $x \in [L, R]$, we have the following identity:
$$
\operatorname{err}_A(x) = \frac{L-1}{x} \operatorname{err}_A(L-1) - \frac{L-1}{x} \operatorname{err}_B(L-1) + \operatorname{err}_B(x). 
$$
\end{lemma}

\begin{proof}[Proof of Lemma~\ref{lem:concat}]
By definition of the counting functions, the number of elements of $A$ up to $x$ splits at $L-1$:
$$
C_A(x) = C_A(L-1) + |A \cap [L, x]|. 
$$
Since $A \cap [L, R] = B \cap[L, R]$ and $x \le R$, we have $$
|A \cap[L, x]| = |B \cap [L, x]| = C_B(x) - C_B(L-1).
$$
Substituting this gives:
$$
C_A(x) = C_A(L-1) - C_B(L-1) + C_B(x). 
$$
Dividing by $x$, we obtain:
$$
\frac{C_A(x)}{x} = \frac{L-1}{x} \frac{C_A(L-1)}{L-1} - \frac{L-1}{x} \frac{C_B(L-1)}{L-1} + \frac{C_B(x)}{x}. 
$$
We substitute \eqref{err functions} for each fraction from above:
$$
\operatorname{err}_A(x) + \alpha = \frac{L-1}{x}(\operatorname{err}_A(L-1) + \alpha) - \frac{L-1}{x}(\operatorname{err}_B(L-1) + \alpha) + (\operatorname{err}_B(x) + \alpha). 
$$
Notice that 
$$
\frac{L-1}{x}\alpha - \frac{L-1}{x}\alpha + \alpha = \alpha.
$$
Subtracting $\alpha$ from both sides yields the desired identity.
\end{proof}

We first prove that the sequence ${\bf s}_{q, \alpha}$ has density $\alpha$.

Let 
$$
C(x) = \sum_{m=1}^x \chi_A(m)\quad \hbox{and}\quad C_k(x) = \sum_{m=1}^x \chi_{A_k}(m)
$$ 
be the counting functions of $A$ and $A_k$ respectively, and define the error terms 
$$
\operatorname{err}(x) = \frac{C(x)}{x} - \alpha\quad \hbox{and}\quad \operatorname{err}_k(x) = \frac{C_k(x)}{x} - \alpha.
$$
We will show $\lim_{x \to \infty} \operatorname{err}(x) = 0$. 

For $x \in I_k = [N_k, N_{k+1}-1]$ (with $k \ge 2$), we know by construction that $\chi_A(m)=\chi_k(m)$ for all $m=N_k, N_k+1,...,x$. Hence 
$$
C(x)-C(N_k-1)=C_k(x)-C_k(N_k-1).
$$
Rewriting this, we expand the counting $C(x)$ function as:
$$
C(x) = C(N_k-1) - C_k(N_k-1) + C_k(x).
$$
By subtracting $\alpha x$ from both sides, substituting 
$$
\alpha x = \alpha(N_k-1) - \alpha(N_k-1) + \alpha x,
$$
and dividing by $x$, we obtain the identity:
\begin{equation}\label{eq:density_recurrence}
\operatorname{err}(x) = \frac{N_k-1}{x} \operatorname{err}(N_k-1) - \frac{N_k-1}{x} \operatorname{err}_k(N_k-1) + \operatorname{err}_k(x).
\end{equation}

By our construction, for any $y \ge N_k - 1 \ge M_k$, we have 
$$
|\frac{C_k(y)}{y} - \alpha_k| \le \frac{1}{k}.
$$
Let $\epsilon_k = \frac{1}{k} + |\alpha_k - \alpha|$. Then by the triangle inequality, 
$$
\left| \frac{C_k(y)}{y} - \alpha \right| \le \epsilon_k.
$$
Since $\alpha_k \to \alpha$, we immediately know $\epsilon_k \to 0$ as $k \to \infty$.

Applying this bound to equation \eqref{eq:density_recurrence} for $y = x$ and $y = N_k-1$, and noting that $\frac{N_k-1}{x} \le 1$, we get:
$$
|\operatorname{err}(x)| \le |\operatorname{err}(N_k-1)| + 2\epsilon_k.
$$
To bound the accumulated error $|\operatorname{err}(N_k-1)|$, we observe that $N_k - 1$ is the maximal element of the \textit{previous} interval $I_{k-1} =[N_{k-1}, N_k-1]$. We apply Lemma \ref{lem:concat} to sets $A$ and $A_{k-1}$ on interval $I_{k-1}$ (note $A\cap I_{k-1}=A_{k-1}\cap I_{k-1}$ by our construction), evaluating at $x = N_k-1$ and $L = N_{k-1}$:
\begin{align*}
\operatorname{err}(N_k-1) &= \frac{N_{k-1}-1}{N_k-1} \operatorname{err}(N_{k-1}-1) \\
&- \frac{N_{k-1}-1}{N_k-1} \operatorname{err}_{k-1}(N_{k-1}-1) + \operatorname{err}_{k-1}(N_k-1).
\end{align*}
Let $\Delta_k = |\operatorname{err}(N_k-1)|$. Because $N_k \ge k N_{k-1}$ and $k \ge 2$, it follows that $\frac{N_{k-1}-1}{N_k-1} < \frac{1}{k}$. 
Furthermore, since $N_{k-1}-1 \ge M_{k-1}$, the terms $|\operatorname{err}_{k-1}(\cdot)|$ are bounded by $\epsilon_{k-1}$. Taking absolute values yields the contraction recurrence:
$$
    \Delta_k \le \frac{1}{k} \Delta_{k-1} + \frac{1}{k} \epsilon_{k-1} + \epsilon_{k-1} \le \frac{1}{k} \Delta_{k-1} + 2\epsilon_{k-1}.
$$
Because $\epsilon_{k-1} \to 0$ and the contraction factor $1/k \to 0$, standard sequence limits guarantee that $\lim_{k \to \infty} \Delta_k = 0$. 
Finally, since $|\operatorname{err}(x)| \le \Delta_k + 2\epsilon_k$, and both terms vanish as $k \to \infty$, we conclude that $\lim_{x \to \infty} \operatorname{err}(x) = 0$.

Next, we prove ${\bf s}_{q, \alpha}$ is uniformly behaved in $\N$.

Recall that from  \eqref{exponential sum decomposition} that for any $k\ge 1$ and rational density $\alpha_k = p_k/q_k$, the indicator function $\chi_k(m)$ of the sequence $A_k$ can be written as
$$
    \chi_k(m) = \alpha_k + D_k(m)
$$
where $D_k(m)$ 
$$
D_k(m) = \sum_{j=1}^{q_k-1} w_{k, j} e^{2\pi i \frac{j}{q_k} s_{q_k}(m)} 
$$
with 
$$
w_{k, j}:=\frac{1}{q_k} \sum_{c \in S_k} e^{-2\pi i \frac{j c}{q_k}}
$$ 
(recall $S_k$ is any fixed subset of $\{1,2,...,q_k\}$ of cardinality $p_k$ and $s_{q_k}(m)$ is the sum of digits of $m$ in base $q_k$).  For $m \in I_k$, recall $\chi_A(m) := \chi_k(m)$. Put $\alpha_A(m) := \alpha_k$ and $D_A(m) := D_k(m)$ for $m \in I_k$. 
By definition, we have the following decomposition:
\begin{equation}\label{the three part decomposition of chi_A}
    \chi_A(m) = \alpha + (\alpha_A(m) - \alpha) + D_A(m).
\end{equation}
 
For any fixed $\theta \in (0, 1)$, our goal is to show the exponential sum 
$$
S_A(x, \theta) = \frac{1}{x} \sum_{m=1}^x \chi_A(m) e^{2\pi i m \theta}
$$ 
tends to $0$ as $x\to \infty$. To this end, in view of \eqref{the three part decomposition of chi_A}, we write
$$
    S_A(x, \theta)= \frac{\alpha}{x} \sum_{m=1}^x e^{2\pi i m \theta}+\frac{1}{x} \sum_{m=1}^x (\alpha_A(m) - \alpha) e^{2\pi i m \theta}+\frac{1}{x} \sum_{m=1}^x D_A(m) e^{2\pi i m \theta}.
$$
Since $\theta\in (0,1)$, the first part tends to $0$ as $x\to \infty$. Since 
$$
\lim_{m\to \infty} \alpha_A(m)=\lim_{k\to \infty} \alpha_k =\alpha,
$$
the second part also tends to $0$ as $x\to \infty$. Now it remains to show that for any fixed $\theta\in (0,1)$, we have
$$
    W_D(x, \theta) := \frac{1}{x} \sum_{m=1}^x D_A(m) e^{2\pi i m \theta} \to 0
$$
as $x\to \infty$.
Consider the split
\begin{align*}
W_D(N_k-1, \theta) &= \frac{N_{k-1}-1}{N_k-1} W_D(N_{k-1}-1, \theta) \\
&\quad + \frac{1}{N_k-1} \sum_{m=1}^{N_k-1} D_{k-1}(m) e^{2\pi i m \theta} \\
&\quad - \frac{N_{k-1}-1}{N_k-1} \left( \frac{1}{N_{k-1}-1} \sum_{m=1}^{N_{k-1}-1} D_{k-1}(m) e^{2\pi i m \theta} \right)
\end{align*}
By the triangle inequality,
\begin{align*}
|W_D(N_k-1, \theta)| 
&\le \frac{N_{k-1}-1}{N_k-1} |W_D(N_{k-1}-1, \theta)| \\
&\quad + \left| \frac{1}{N_k-1} \sum_{m=1}^{N_k-1} D_{k-1}(m) e^{2\pi i m \theta} \right| \\
&\quad + \frac{N_{k-1}-1}{N_k-1} \left| \frac{1}{N_{k-1}-1} \sum_{m=1}^{N_{k-1}-1} D_{k-1}(m) e^{2\pi i m \theta} \right|\\
& = \frac{N_{k-1}-1}{N_k-1} |W_D(N_{k-1}-1, \theta)|+ U_{k-1}(N_k-1) \\
&+ \frac{N_{k-1}-1}{N_k-1} U_{k-1}(N_{k-1}-1)\\
& \le \frac{1}{k} |W_D(N_{k-1}-1, \theta)|+ U_{k-1}(N_k-1) + \frac{1}{k} U_{k-1}(N_{k-1}-1)
\end{align*}
where 
$$
U_{k-1}(y):=\sup_\theta \left| \frac{1}{y} \sum_{m=1}^y D_{k-1}(m) e^{2\pi i m \theta} \right|.
$$
Since $|U_{k-1}(y)|\le \frac{1}{k}$ for $y\ge N_{k-1}-1$, the contraction inequality above gives $\lim_{k\to \infty} |W_D(N_k-1, \theta)|=0$.

Finally we show $|W_D(x, \theta)|\to 0$ as $x\to \infty$. This follows from the following claim:
\begin{equation}\label{passing to W_D x}
    |W_D(x, \theta)| \le |W_D(N_k-1, \theta)| + U_k(x) + U_k(N_k-1).
\end{equation}
To verify this, we use the same splitting argument. For $x \in I_k$, we split the sum at the lower boundary $N_k-1$:
$$
W_D(x, \theta) = \frac{N_k-1}{x} W_D(N_k-1, \theta) + \frac{1}{x} \sum_{m=N_k}^x D_A(m) e^{2\pi i m \theta}. 
$$
Because $m \in [N_k, x]$ implies $m \in I_k$, we substitute $D_A(m) = D_k(m)$. We then write the partial sum from $N_k$ to $x$ as the difference of two sums starting from $m=1$:
$$
\sum_{m=N_k}^x D_k(m) e^{2\pi i m \theta} = \sum_{m=1}^x D_k(m) e^{2\pi i m \theta} - \sum_{m=1}^{N_k-1} D_k(m) e^{2\pi i m \theta}. 
$$
Dividing by $x$, taking absolute values, and noting that $\frac{N_k-1}{x} \le 1$, we obtain:
\begin{align*} 
|W_D(x, \theta)| &\le |W_D(N_k-1, \theta)| \\
&+ \left| \frac{1}{x} \sum_{m=1}^x D_k(m) e^{2\pi i m \theta} \right| + \left| \frac{1}{N_k-1} \sum_{m=1}^{N_k-1} D_k(m) e^{2\pi i m \theta} \right|. 
\end{align*}
Replacing the sums with our uniform bounds yields \eqref{passing to W_D x}. It completes the proof of the corollary. 

\end{proof}

\section{\bf Denjoy Counterexamples and \texorpdfstring{$\ba$}{ba}-MLS}~\label{sec:8}

Recall that we use $\T=\{ z\in {\mathbb C} \;|\; |z|=1\}$ to denote the unit circle in the complex plane. Suppose $f: \T\to T$ is an irrational orientation-preserving homeomorphism. It is known that there is a continuous surjective map $h: \T\to \T$ such that 
\begin{equation}~\label{conj}
f\circ h= h\circ r_{\rho},
\end{equation}
where $r_{\rho} (z) =e^{2\pi i\rho}z$ is the rigid rotation and $0< \rho<1$ is an irrational number called the rotation number of $f$. When $h$ is a homeomorphism, then $\{ f^{n}\}_{n=0}^{\infty}  =\{ h\circ r_{\rho}^{n}\circ h\}_{n=0}^{\infty}$. Thus, $\{f^{n}\}_{n=0}^{\infty}$ is an equicontinuous family, which is equivalent to $h$ being a homeomorphism. We call $f$ a Denjoy counterexample if $h$ is not a homeomorphism. Thus, it is equivalent to saying that $\{ f^{n}\}_{n=0}^{\infty}$ is not an equicontinuous family, while in~\cite{FJ}, we have proved that $\{ f^{n}\}_{n=0}^{\infty}$ is always mean-Lyapunov stable (MLS) in the sense of Formi. 

Suppose $\ba=(a_{n})_{n=1}^{\infty}$ is a uniformly behaved sequence in $\N$. The problem raised in~\cite{JL} is that is a Denjoy counterexample $f$ (more precisely, the family $\{ f^{n}\}_{n=0}^{\infty}$) $\ba$-MLS? In this section, we give an affirmative answer. 

Suppose $f: \T\to \T$ is a Denjoy counterexample with rotation number $0<\rho<1$. Then, for every $z\in \T$, the $\omega$-limit set $\omega (z)$ is a Cantor set $\Lambda$, which is independent of $z$. Here $\Lambda$ is also called the non-wandering set for $f$. 

\medskip
\begin{theorem}~\label{dce}
Suppose $\ba=(a_{n})_{n=1}^{\infty}$ is a uniformly behaved sequence in $\N$. 
Then for every Denjoy counterexample, $f|\Lambda: \Lambda\to \Lambda$ is $\ba$-MLS and $\hbox{Basin}_{\ba} (\Lambda) =\T$
 \end{theorem}

\begin{proof}
For any $x, y\in S^{1}$, let $[x,y]$ be the shortest arc with endpoints $x$ and $y$. We use $|x-y|$ to denote the arc length of $[x,y]$. 
Assume the total length of $S^{1}$ is $1$. Since $T$ is a Denjoy counter-example,  $\Lambda$ is a Cantor set and 
$$
S^{1}\setminus \Lambda=\cup I
$$ 
is the union of all wandering intervals. 
We have that 
$$
\sum_{I} |I| \leq 1.
$$

For any $x\in S^{1}\setminus \Lambda$, it is in a wandering interval $I=(a,b)$, where $a, b\in \Lambda$. Let $I_{n} =T^{n}(I)$, $n=0, 1, \cdots$. Then we have 
$$
\sum_{n=0}^{\infty} |I_{n}| \leq 1.
$$
Thus $|I_{n}|\to 0$ as $n\to \infty$.
Since $T^{n}(x) \in I_n$ and $T^{n}(a)\in \overline{I}_{n}$, we have that
$$
\lim_{n\to +\infty} |T^{n} (a)- T^{n}(x)| = \lim_{n\to +\infty}
|I_n| = 0,  
$$
which implies that $\mathcal{X}=(S^{1}, T)$ is MMA because $T: \Lambda\to \Lambda$ is minimal. 

Consider the set ${\mathcal W}$ of all wandering intervals, which is countable. We partition it into  full orbits 
$$
{\mathcal W} =\{ I_{m,n}\; |\; I_{m, n} =T^{n} (I_{m, 0}),\;\; 0\leq m< L,\; n\in {\mathbb Z}\},
$$  
where $L$ is the number of full orbits of wandering intervals. Here
$L$ is either a positive integer or $\infty$. Since $\Lambda$ is a Cantor set, we have
$$
S^{1} =\overline{\bigcup_{0\le m < L} \bigcup_{n\in {\mathbb Z}} I_{m,n}}
$$ 

Let $h$ be the semi-conjugacy between $T$ and the rigid rotation $R_{\rho}$. See  (\ref{conj}). 
Then the image $ h(I_{m,n})$ is a singleton $\{x_{m,n}\}$
 and we write $x_{m, n}=h(I_{m, n})$. By (\ref{conj}),
\begin{equation}\label{hh1}
\{ x_{m,n} =h(I_{m, n}) = R^{n}_{\rho} (x_{m,0}) \;|\; n\in {\mathbb Z}\}
\end{equation}  
is the full orbit of $x_{m, 0}$ under iterations of $R_{\rho}$ for any fixed $0\leq m<L$.

Also notice that  $h$ is monotonically increasing. So,  if $x$ and $y$ are two points in the Cantor set $\Lambda$, we have
\begin{equation}\label{hh2}
	 I_{m,n} \subset [x, y]     \quad\mbox{\rm  iff}\quad   x_{m,n} \in [h(x), h(y)]. 
\end{equation}      

Since $\ba=(a_{n})_{n=1}^{\infty}$ is uniformly behaved in $\N$,
$$
\lim_{N\to \infty} \frac{1}{N} \sum_{n=1}^{N} e^{2\pi i a_{n} \rho} =0.
$$

The Wely criterion  (see~\cite{KN}) (or apply Corollary~\ref{cor:uet2} on the characteristic function $1_{[z,w]}$) implies for any $z, w\in \T$, 
$$
\lim_{n\to \infty} \frac{\#(\{ n\;|\; x_{m, a_{n}}\in [z, w], \; -N \leq a_{n}\leq 0\})}{N} = |z-w|.
$$

We first assume that the non-wandering set $\Lambda$ has zero Lebesgue measure.
Under this assumption, we have that 
$$
\sum_{0\le m< L} \sum_{n\in {\mathbb Z}} |I_{m,n}| =1.
$$
Moreover, for any two points $x\not= y\in \Lambda$,
\begin{equation}~\label{zeq}
|x-y| =\sum_{I\in {\mathcal W}, I\subset [x,y]} |I|.
\end{equation}

For any $N\ge 1$, consider the rectangle
$$
      R_N=\{ (m, n)\in \mathbb{N}\times \mathbb{Z}\; |\;  0\le m \le N \wedge (L-1), |n|\le N\},
$$
where $N\wedge (L-1)= min\{ N, L-1\}$.
For any $\epsilon >0$, we have a large integer $N_{0}\ge 1$ such that 
$$
\sum_{(m, n )\in \mathbb{N}\times \mathbb{Z} \setminus R_{N_0}} |I_{m,n}| < \epsilon.
$$
Since $h$ is uniformly continuous, we can find a $0< \delta\leq \epsilon$ such that for any $x\not= y\in \Lambda$ with $|x-y|<\delta$,
$$
0< |h(x)-h(y)| < \frac{\epsilon}{(N_{0}\wedge (L-1)+1)(2N_{0}+1)}.
$$ 
Let 
$$
E=\bigcup_{(m, l)\in R_{N_0}} E_{m,l}
$$
where
$$
E_{m,l}=\{0\leq n<\infty \;|\; I_{m,-a_{n}+l} \subset [x,y]\}.
$$
For any fixed $(m, l)\in R_{N_0}$,  we have
\begin{align*}
	\lim_{N\to \infty} \frac{\#(E_{m,l}\cap [1,N])}{N} & =
 \lim_{N\to \infty} \frac{\#(\{ n\;|\; I_{m, a_{n}+l}\subset [x, y], \; -N\leq a_{n}\leq 0\})}{N} \\
&=   
        \lim_{N\to \infty} \frac{\#(\{ n\;|\; x_{m,a_{n}+l}\in [h(x), h(y)], \; -N \leq a_{n}\leq 0\})}{N} 
\\
& =   |h(x)-h(y)| >0.
\end{align*}
Therefore,
$$
\limsup_{N\to \infty} \frac{\#(E\cap [1,N])}{N} = (N_{0}\wedge(L-1)+1) (2N_{0}+1) |h(x)-h(y)| < \epsilon
$$
For any $n\not\in E$, the interval $[f^{n}(x), f^{n}(y)]$ contains only wandering intervals from
$$
{\mathcal W}_{N_{0}} =\{ I_{m,n} =f^{n} (I_{m, 0})\; |\;  (m,n)\in \mathbb{N}\times \mathbb{Z} \setminus R_{N_0}\}.
$$ 
From (\ref{zeq}),  we have that
$$
|f^{n}(x)-f^{n}(y)| \leq \sum_{(m,n) \in \mathbb{N}\times \mathbb{Z} \setminus R_{N_0}} |I_{m,n}| <\epsilon.
$$
Consider 
$$
E_{\epsilon, N}^{\ba} (x, y) =\{ 1\leq n\leq N\;|\; |f^{a_{n}}x-f^{a_{n}}y|\geq \epsilon\}.
$$
Then $E_{\epsilon, N}^{\ba} (x, y)\subset E\cap[1,N]$. Thus, 
$$
\limsup_{N\to \infty} \frac{\#(E_{\epsilon, N}^{\ba} (x, y))}{N}\leq 
\limsup_{N\to \infty} \frac{\#(E\cap [1,N])}{N} <\epsilon.
$$
From Definition~\ref{amls},  $f|\Lambda: \Lambda\to \Lambda$ is $\ba$-MLS. 
 
When the non-wandering set $\Lambda$ has a positive Lebesgue measure, there is another Denjoy counterexample $\widetilde{f}$ whose non-wandering set $\widetilde{\Lambda}$ has zero Lebesgue measure such that both of them are semi-conjugate to the same rigidity rotation $R_{\rho}$. That is, we have two continuous onto maps $h, \widetilde{h}: {\mathbb T}\to {\mathbb T}$ such that 
$$
h\circ f= r_{\rho}\circ h \quad \hbox{and}\quad \widetilde{h}\circ \widetilde{f}= r_{\rho} \circ \widetilde{h}.
$$
Now we can define
$$
\widehat{h}  : {\mathbb T}\to {\mathbb T}
$$  
which formally can be written as $\widetilde{h}^{-1} \circ h$. It maps every wandering interval to the corresponding wandering interval bijectively and preserves the order of wandering intervals. Furthermore, it maps $\Lambda$ to $\widetilde{\Lambda}$ bijectively. Thus, it is a homeomorphism of the circle such that
$$
\widehat{h} \circ f = \widetilde{f} \circ \widehat{h}.
$$ 
Since $\widetilde{f}$ is $\ba$-MMLS and since $f$ is topologically conjugate to $\widetilde{f}$, we get that $f$ is $\ba$-MMLS.

For a Denjoy counterexample $f$,  since $\omega (w) =\T$ for all $z\in \T$, so $\hbox{Basin}_{\ba}(\Lambda) =\T$. This completes the proof of the theorem.
\end{proof}

Recall 
$$
S_{N}^{\ba} \phi (x) =\frac{1}{N} \sum_{n=1}^{\infty} \phi (f^{a_{n}}x).
$$

\medskip
\begin{corollary}
Suppose $\ba=(a_{n})_{n=1}^{\infty}$ is a uniformly behaved sequence in $\N$ and suppose $f: \T\to \T$ is a Denjoy counterexample and $\mu$ is the unique ergodic $f$-invariant probability measure on $\T$. Then for every $\phi \in L^{2}(\mu)$,  
$$
\lim_{N\to \infty} \Big\|S_{N}^{\ba} \phi -\int_{\T} \phi \;d\mu\Big\|_{L^{2}(\mu)} =0. 
$$
Moreover, for $\phi \in C(\T)$, 
$$
\lim_{N\to \infty} S_{N}^{\ba} \phi (x) =\int_{\T} \phi \;d\mu, \quad \hbox{for every $x\in \T$}.
$$
The convergence is uniform on the Cantor set $\Lambda$.
\end{corollary}

 A Sturmian sequence records all intersection points with horizontal and vertical lines in the lattice $\Z\times\Z$ for a straight line passing through $0$ with an irrational slope. A Sturmian dynamical system is the smallest shift-invariant subset of the $2$-adic one-sided symbolic dynamical system containing this Sturmian sequence. The proof of Theorem~\ref{dce} naturally extends to every Sturmian dynamical system.

Suppose 
$$
\Sigma=\{0,1\}^{\N}=\{ w=i_{0}i_{1}\cdots i_{k-1}\cdots \;|\; i_{k-1}\in \{0,1\}, k=1,2, \cdots\}
$$
is the symbolic space and 
$$
\sigma : w=i_{0}i_{1}\cdots i_{k-1}\cdots\to \sigma (w) =i_{1}\cdots i_{k-1}\cdots
$$
is the shift map. We call $\sigma$ (or more precisely, $\{ \sigma^{n}\}_{n=0}^{\infty}$) the $2$-adic one-sided symbolic dynamical system. 

Suppose $0<\alpha<1$ is an irrational number. Then it gives a partition $I_{0}=[0, 1-\alpha)$ and $I=[1-\alpha, 1)$ of the interval $I=[0,1]$. Consider the irrational rotation 
$$
r_{\alpha} (t) =t+\alpha \pmod{1}.
$$
For any $t\in [0,1]$, define 
\[
i_{k}=i_k(t)=
\begin{cases}
0,& r_\alpha^k t\in I_0,\\
1,& r_\alpha^k t\in I_1.
\end{cases}
\]
Then we have a Sturmian sequence $w=i_{0}i_{1}\cdots i_{k-1}\cdots$. Its orbit closure is 
$$
X=\overline{\{ \sigma^{n} (w)\}_{n=0}^{\infty}},
$$
which is independent of $t$.
Then $\sigma: X\to X$ is a Sturmian dynamical system. It is minimal and uniquely ergodic

Consider $\T=[0,1]/\{0\sim 1\}$ as a model of the unit circle. There is a continuous factor map
\[
\pi:X\longrightarrow\mathbb T
\]
such that
\[
\pi\circ\sigma=r_\alpha\circ\pi.
\]
Moreover, except over the orbit of the partition boundary $B=\{0,1-\alpha\}$, $\pi$ is
one-to-one. Thus, the Sturmian system is an almost one-to-one
extension of the irrational rotation.

\medskip
\begin{theorem}~\label{sds}
Suppose $\ba=(a_{n})_{n=1}^{\infty}$ is a uniformly behaved sequence in $\N$. 
Then every Sturmian dynamical system $\sigma: X\to X$ is $\ba$-MLS. 
 \end{theorem}

\medskip
\begin{corollary}
Suppose $\ba=(a_{n})_{n=1}^{\infty}$ is a uniformly behaved sequence in $\N$ and suppose $f: X\to X$ is a Sturmian dynamical system and $\mu$ is the unique ergodic $f$-invariant probability measure on $X$. Then for every $\phi \in L^{2}(\mu)$,  
$$
\lim_{N\to \infty} \Big\|S_{N}^{\ba} \phi -\int_{\T} \phi \;d\mu\Big\|_{L^{2}(\mu)} =0. 
$$
Moreover, for $\phi \in C(X)$, 
$$
\lim_{N\to \infty} S_{N}^{\ba} \phi (x) =\int_{\T} \phi \;d\mu, \quad \hbox{for every $x\in X$ uniformly}.
$$
\end{corollary}

\section{\bf Interval maps with zero topological entropy and \texorpdfstring{$\ba$}{ba}-MLS}~\label{sec:9}

Suppose $I=[a, b]\subset {\mathbb R}$ is a closed interval and $f: I\to I$ is a continuous map. 
Suppose the topological entropy $ent(f) =0$. We call such an interval map an interval map with zero topological entropy. 

For an interval map with zero topological entropy $f: I\to I$, it cannot have 
any horseshoe-type invariant subset in $I$ (see~\cite[pp. 38-39]{JNon} for more details). Thus, $f$ can only have periodic points of period $2^{n}$ for some $n\geq 0$, plus possibly a Cantor set $\Lambda$ such that for any non-periodic point $x\in I$, the omega limit set $\omega (x) =\Lambda$. We call such a Cantor set the Cantor attractor for $f$. When $f$ has no Cantor attractor, it (more precisely, the family $\{f^ {n} \}_{n=0} ^{\infty}$) is equicontinuous. Thus, we only need to discuss an interval map with zero topological entropy with a Cantor attractor. In this case, $f$ has periodic points of period $2^{n}$ for all $n\geq 0$ and a Cantor set $\Lambda$. Let 
${\mathcal P}$ be the set of all periodic points of period $2^{n}$ for all $n\geq 0$. Then for any $x\in I\setminus {\mathcal P}$, $\omega (x)=\Lambda$.

Suppose $f$ is an interval map with zero topological entropy with a Cantor attractor $\Lambda$. 
We can find a sequence of sets
$$
\eta_{n}=\{ I_{n,k}\;|\; 0\leq k\leq 2^{n}-1\},\;\; n\in\mathbb{N},
$$
of closed intervals $I_{n,k}$ such that 
\begin{itemize}
\item[1)] for each $n\geq 1$, intervals in $\eta_{n}$ are pairwise disjoint;
\item[2)] $f(I_{n, k}) =I_{n, k+1 \pmod{2^{n}}}$ for any $n\geq 1$ and $0\leq k\leq 2^{n}-1$;
\item[3)] for each $n\geq 1$ and $I_{n, k}\in \eta_{n}$, two and only two intervals $I_{n+1, k}$ and $I_{n+1, k+2^{n}}$ in $\eta_{n+1}$ are sub-intervals of $I_{n, k}$, that is,
$$
I_{n+1, k}\cup I_{n+1, k+2^{n}}\subseteq I_{n, k};
$$
\item[4)] $\Lambda \subseteq \cap_{n=1}^{\infty} \cup_{k=0}^{2^{n}-1} I_{n,k}$. (More precisely, $\Lambda =\partial (\cap_{n=1}^{\infty} \cup_{k=0}^{2^{n}-1} I_{n,k})$.)
\end{itemize}
 
We put a symbolic coding on each interval $I_{n,k}$ in $\eta_{n}$ for $n\geq 1$ and $0\leq k\leq 2^{n}-1$.
Consider the binary expansion of $k$ as
$$
k= i_{0} + i_{1} 2+ \cdots i_{m}2^{m} +\cdots +i_{n-1}2^{n-1}
$$
where $i_{0}, i_{1}, \cdots, i_{m}, \cdots, i_{n-1} =0$ or $1$. 
Let us only remember the coding $w_{n}=i_{0}i_{1}\cdots i_{m}\cdots i_{n-1}$ and label $I_{n, k}$ by $w_{n}$, that is, $I_{n, k}=I_{w_{n}}$. 

Define the space of codings
$$
\Sigma_{n} =\{ w_{n} =i_{0}i_{1}\cdots i_{m}\cdots i_{n-1}\;|\; i_{m}\in \{0,1\},\; m=0, 1, \cdots, n-1\}
$$
with the product topology.  
We have a natural shift map 
$$
\sigma_{n}(w_{n}) =i_{1}\cdots i_{m}\cdots i_{n-1}: \Sigma_{n}\to \Sigma_{n-1}.
$$
It is a continuous $2$-to-$1$ map. Then we have an inverse limit system 
$$
\{ (\sigma_{n}: \Sigma_{n}\to \Sigma_{n-1})\;; \; n\in \mathbb{N}\}.
$$
Let 
$$
(\sigma: \Sigma \to \Sigma) =\lim_{\longleftarrow} \;(\sigma_{n}: \Sigma_{n}\to \Sigma_{n-1}).
$$
Explicitly, we have that
$$
\Sigma=\{ w =i_{0}i_{1}\cdots i_{n-1}\cdots \;|\; i_{n-1}\in \{0,1\},\; n\in \mathbb{N} \}
$$
and
$$
\sigma: w=i_{0}i_{1}\cdots i_{n-1}\cdots \to \sigma(w) =i_{1}\cdots i_{n-1}\cdots. 
$$

Consider the metric $d(\cdot, \cdot)$ on $\Sigma$ defined as 
$$
d (w, w') =\sum_{n=1}^{\infty} \frac{|i_{n-1}-i_{n-1}'|}{2^{n}}
$$
for $w=i_{0}i_{1}\cdots i_{n-1}\cdots$ and $w'=i_{0}'i_{1}'\cdots i_{n-1}'\cdots$. 
It induces the same topology as the inverse limit and makes $\Sigma$ a compact metric space. 

On $\Sigma$, we have a map called the {\em adding machine} denoted as $\hbox{add}$ and defined as follows: for any $w=i_{0}i_{1}\cdots \in \Sigma$, consider the formal binary expansion 
$a=\sum_{n=1}^{\infty} i_{n-1}2^{n-1}$, then $a+1= \sum_{n=1}^{\infty} i_{n-1}'2^{n-1}$ has a unique formal binary expansion. 
Here ``a+1'' is just notation. It means if $i_{0}=0$, then $i_{0}'=1$ and all other $i_{n}'=i_{n}$ and if $i_{0}=1$, then $i_{0}'=0$ and then consider $i_{1}+1$, and so on.
The adding machine is 
$$
add (w) =i_{0}'i_{1}'\cdots i_{n-1}'\cdots: \Sigma\to \Sigma.
$$
It is a homeomorphism of $\Sigma$ to itself. Moreover, we have

\medskip
\begin{lemma}~\label{sca}
The adding machine $\hbox{add}$ is minimal and equi-continuous.
\end{lemma}

We leave the proof of this lemma for the reader since it is not difficult.  

For a point $w=i_{0}i_{1}\cdots i_{n-1}\cdots \in \Sigma$, let $w_{n}=i_{0}i_{1}\cdots i_{n-1}$. 
We use 
$$
[w]_{n}=\{ w'\in \Sigma \;|\; w_{n}'=w_{n}\}
$$
to denote the $n$-cylinder containing $w$. 
One can check that for every $w\in \Sigma$, 
$$
\cdots \subset I_{w_{n}} \subset I_{w_{n-1}}\subset \cdots \subset I_{w_{2}}\subset I_{w_{1}},
$$
is a nested sequence of closed intervals. Therefore
$$
I_{w} =\cap_{n=1}^{\infty} I_{w_{n}}
$$
is a non-empty, connected, and compact subset of $I$. Moreover, we have that $f(I_{w}) =I_{add(w)}$ and
$$
\Lambda \subseteq \cup_{w\in \Sigma} I_{w}, \quad \hbox{more precisely, $\Lambda=\partial (\cup_{w\in \Sigma} I_{w})$}.
$$ 

The set $\mathcal{C}=\{ [w]_{n} \;| \; w\in \Sigma, n\in \mathbb{N}\}$ of all $n$-cylinders forms a topological basis for $\Sigma$. 
Let $\mathcal{B}$ be the $\sigma$-algebra generated by $\mathcal{C}$. We have a standard probability measure $\nu$ defined 
on $\mathcal{B}$ such that $\nu ([w]_{n}) =1/2^{n}$ for all $w\in \Sigma$. 

\medskip
\begin{lemma}~\label{erg}
The measure $\nu$ is $\hbox{add}$-invariant and ergodic.
\end{lemma} 

We have two different cases:
\begin{itemize}
\item[(a)] there is a point $w^{0}\in \Sigma$ such that $I_{w^{0}}=\{x_{w^{0}}\}$ contains only one point or 
\item[(b)] all $I_{w}$ for $w\in \Sigma$ are closed intervals.
\end{itemize}

In Case $(a)$, we have that $\omega (x)=\omega (x_{w^{0}})$.  Without loss of generality, we assume $x=x_{w^{0}}$ 
and every $I_{w}=\{x_{w}\}$ contains only one point. Let 
$$
\tau_{n}=\max_{w_{n}\in \Sigma_{n}} |I_{w_{n}}|.
$$ 
We claim that $\tau_{n}\to 0$ as $n\to \infty$. We prove it by contradiction. 
If there is a subsequence $\{n_{k}\}_{k=1}^{\infty}$ 
of the natural numbers and a number $\epsilon_{0}>0$ such that $\tau_{n_{k}}\geq \epsilon_{0}$, then we have 
an interval $I_{w_{n_{k}}}\in \eta_{n_{k}}$ such that $|I_{w_{n_{k}}}| \geq \epsilon_{0}$. Since $\Sigma$ is a compact metric space, 
we have a convergent subsequence of $\{w^{n_{k}}\}_{k=1}^{\infty}$ in $\Sigma$. Suppose $\{w^{n_{k}}\}_{k=1}^{\infty}$ is itself 
a convergent sequence with the limit point $w\in \Sigma$, then the interval $I_{w_{n_{k}}}$ converges to an interval $I_{w}$ as $k\to \infty$. 
The length $|I_{w}|$ is greater than $\epsilon_{0}$. This contradicts the fact that $I_{w}$ contains only one point. This proves the claim. 

\medskip
\begin{lemma}~\label{IIa}
Case $(a)$ is equivalent to $f|\Lambda$ being equi-continuous. Thus in Case (a), $f|\Lambda$ is $\ba$-MLS for any sequence $\ba$.
\end{lemma} 

See~\cite[Lemmas 5 and 7]{JNon} for a proof. 

In Case (b), $f|\Lambda$ is not equi-continuous. In~\cite{JNon}, we have proved that $f|\Lambda$ is mean-Lyapunov stable (MLS) in the sense of Formin~\cite{Fo}. In this section, we generalize this result to the following theorem. 

\medskip
\begin{theorem}~\label{zte}
Suppose $\ba=(a_{n})_{n=1}^{\infty}$ is a uniformly behaved sequence in $\N$. 
Then, for any interval map with zero topological entropy with Cantor attractor $\Lambda$, $f|\Lambda$ is $\ba$-MLS and $\hbox{Basin}_{\ba} (\Lambda)=I\setminus {\mathcal P}$.
\end{theorem}

\begin{proof}
Since $\hbox{add}: \Sigma\to \Sigma$ is equi-continuous, thus, it is $\ba$-MLS, and since $\nu$ is $\hbox{add}$-invariant and ergodic, Corollary~\ref{cor:uet2} (by applying on the characteristic function $1_{A}$ and by using continuous function approximations) implies that 
\begin{equation}~\label{dent}
\lim_{N\to \infty}  \frac{\#(\{ 1\leq n\leq N \;|\: \hbox{add}^{a_{n}}(w)\in A\})}{N} 
\end{equation}~\label{den}
$$
=\lim_{N\to \infty}  \frac{\#(\{1\leq n\leq N\;|\;  \hbox{add}^{-a_{n}}(w)\in A\})}{N} = \nu (A).
$$
for any $A\in \mathcal{B}$..

For any $\epsilon >0$, since $I_{w}\cap I_{w'}=\emptyset$ for all $w\not= w'\in \Sigma$ 
and since $\sum_{w\in \Sigma} |I_{w}| \leq |I|<\infty$, there are an integer $N_{0}> |I|/\epsilon+1$ and
$0\leq m_{0} \leq  |I|/\epsilon +1$ points, denoted as 
$w^{j}$, $1\leq j\leq m_{0}$, in $\Sigma$ such that for any $w\not=w^{j}\in \Sigma$ for all $1\leq j\leq m_{0}$ and $n\geq N_{0}$, 
$|I_{w_{n}}| < \epsilon$. 

Let $N_{1}>N_{0}$ be an integer such that $\nu ([w]_{N_{1}}) <\epsilon/m_{0}$ for all $w\in \Sigma$. 
We have a number $\delta >0$ such that for any $u, v\in \Lambda$ with $|u-v|<\delta$, the interval $[u,v] \subset I_{w^{u,v}_{N_{1}}}$
for some $w^{u,v}\in \Sigma$. For any given $|u-v|<\delta$ and for each $1\leq j\leq m_{0}$, define
$$
E_{j}=\{n\in \mathbb{N}\;|\; add^{-a_{n}}([w^{j}]_{N_{1}})= [w^{u,v}]_{N_{1}}\}.
$$ 
From~\ref{dent}, we have that 
$$
\limsup_{N\to \infty} \frac{\#(E_{j}\cap [1,N])}{N} =\nu ([w^{u,v}]_{N_{1}}) < \frac{\epsilon}{m_{0}}.
$$
Let $E=\cup_{j=1}^{m_{0}} E_{j}$. Then we have 
$$
\limsup_{N\to \infty} \frac{\#(E\cap [1,N])}{N}  \leq \limsup_{N\to \infty} \sum_{j=1}^{m_{0}} \frac{\#(E_{j}\cap [1,N])}{N}  < \epsilon.
$$

For any $n\in \mathbb{N}\setminus E$, $add^{a_{n}} ([w^{u,v}]_{N_{1}}) \not=  [w^{j}]_{N_{1}}$ for all $1\leq j\leq m_{0}$. 
This implies $f^{a_{n}}u, f^{a_{n}}v\in I_{w_{N_{1}}}$ for $w\not= w^{j}$ for all $1\leq j\leq m_{0}$. Thus, 
\begin{equation}~\label{less}
|f^{a_{n}}u-f^{a_{n}}v| <\epsilon, \quad \forall\; n\in {\mathbb N}\setminus E.
\end{equation}
Let
$$
E_{\epsilon, N}^{\ba} (u,v) =\{ 1\leq n\leq N\;|\; |f^{a_{n}}u-f^{a_{n}}v|\geq \epsilon\}.
$$
Then we have that $E_{\epsilon, N}^{\ba} (u,v) \subseteq E\cap [1,N]$. Thus,
$$
\limsup_{N\to \infty} \frac{\#(E_{\epsilon, N}^{\ba}(u,v))}{N}\leq  \limsup_{N\to \infty} \frac{\#(E\cap [1,N])}{N} <\epsilon.
$$
From Definition~\ref{amls}, $f: \Lambda\to \Lambda$ is $\ba$-MLS.

For any $x\in I\setminus {\mathcal P}$, 
since $\omega (x)=\Lambda$, we have that
$$
\hbox{Basin}_{\ba}(\Lambda) =I\setminus {\mathcal P}.
$$
This completes the proof. 
\end{proof}

Suppose $\ba=(a_{n})_{n=1}^{\infty}$ is a uniformly behaved sequence in $\N$. Suppose $f: I\to I$ is an interval map with zero topological entropy and a Cantor attractor $\Lambda$. Suppose $\mu_{\Lambda}$ is the unique ergodic $f|\Lambda$-invariant probability measure and, for any periodic orbit ${\mathcal O}(n)$ of period $2^{n}$ in ${\mathcal P}$, $\mu_{{\mathcal O}(n)}$ is the unique ergodic $f|{{\mathcal O}(n)}$-invariant probability measure. Recall that 
Recall 
$$
S_{N}^{\ba} \phi (x) =\frac{1}{N} \sum_{n=1}^{\infty} \phi (f^{a_{n}}x).
$$

\medskip
\begin{corollary}
For every $\phi \in L^{2}(\mu_{\Lambda})$,  
$$
\lim_{N\to \infty} \Big\|S_{N}^{\ba} \phi -\int_{\T} \phi \;d\mu\Big\|_{L^{2}(\mu_{\Lambda})} =0
$$
and for every $\phi \in L^{2}(\mu_{{\mathcal O}(n)})$
$$
\lim_{N\to \infty} \Big\|S_{N}^{\ba} \phi -\int_{\T} \phi \;d\mu\Big\|_{L^{2}(\mu_{{\mathcal O}(n)})} =0.
$$
Moreover,  every $\phi \in C(I)$, 
$$
\lim_{N\to \infty} S_{N}^{\ba} \phi (x)  =\int_{I} \phi \;d\mu_{\Lambda}, \quad \hbox{for every $x\in I\setminus {\mathcal P}$},
$$
the convergence is uniform on the Cantor attractor $\Lambda$,
and 
$$
\lim_{N\to \infty} S_{N}^{\ba}\phi (x) =\int_{I} \phi \;d\mu_{{\mathcal O}(n)}, \quad \hbox{for every $x\in {\mathcal O}(n)$}.
$$
\end{corollary}

\end{document}